\documentclass[11pt]{amsart}
\usepackage[a4paper,margin=27mm]{geometry}
\usepackage[T1]{fontenc}
\usepackage{lmodern}
\usepackage{amssymb,mathtools}
\usepackage{microtype}
\usepackage{booktabs}
\usepackage{enumitem}
\usepackage{graphicx}
\usepackage{xcolor}
\usepackage{xurl}
\usepackage{hyperref}
\hypersetup{
  pdfauthor={Santiago Pineda Montoya, Edisson Gallego Gonz\'alez, Jaiberth Porras Barrera, Johan Heriberto R\'ua Mu\~noz},
  pdftitle={Sharp Leaf Bounds and Intrinsic Distances for Merge Trees},
  pdfkeywords={merge trees; interleaving distance; intrinsic metric; leaf capacity; geodesics; bottleneck distance},
  colorlinks=true,linkcolor=red!75!black,citecolor=blue!80!black,urlcolor=green!45!black}
\numberwithin{equation}{section}
\setlist[enumerate,1]{label=\textup{(\roman*)},leftmargin=*,widest=iii,itemsep=2pt,topsep=4pt}

\newtheorem{theorem}{Theorem}[section]
\newtheorem{lemma}[theorem]{Lemma}
\newtheorem{proposition}[theorem]{Proposition}
\newtheorem{corollary}[theorem]{Corollary}
\newtheorem{mainthm}{Theorem}

\newtheorem{maincor}[mainthm]{Corollary}
\newtheorem*{conj}{Conjecture}
\theoremstyle{definition}

\newtheorem{example}[theorem]{Example}
\theoremstyle{remark}
\newtheorem{remark}[theorem]{Remark}

\newcommand{\R}{\mathbb R}
\newcommand{\Z}{\mathbb Z}
\newcommand{\MT}{\mathrm{MT}}
\newcommand{\Bars}{\operatorname{Bar}}
\newcommand{\Prn}{\operatorname{Pr}}
\newcommand{\Comb}{\operatorname{Comb}}
\newcommand{\Lv}{\operatorname{Lv}}
\newcommand{\cT}{\mathcal T}
\newcommand{\cD}{\mathcal D}
\newcommand{\cF}{\mathcal F}
\newcommand{\bL}{\mathbb L}
\DeclareMathOperator{\LCA}{LCA}
\DeclareMathOperator{\shift}{sh}
\DeclareMathOperator{\sep}{sep}

\begin{document}

\title[Leaf bounds and intrinsic distances for merge trees]{Sharp Leaf Bounds and Intrinsic Distances for Merge Trees}

\author[S. Pineda Montoya]{Santiago Pineda Montoya}
\address{Universidad Nacional de Colombia, Sede Medell\'in, Medell\'in, Colombia}
\email{sapinedamo@unal.edu.co}
\author[E. Gallego Gonz\'alez]{Edisson Gallego Gonz\'alez}
\address{Universidad EAFIT, Medell\'in, Colombia}
\email{egalleg8@eafit.edu.co}
\author[J. Porras Barrera]{Jaiberth Porras Barrera}
\address{Universidad Nacional de Colombia, Sede Leticia, Leticia, Amazonas, Colombia}
\email{jporras@unal.edu.co}
\author[J. H. R\'ua Mu\~noz]{Johan Heriberto R\'ua Mu\~noz}
\address{Universidad de Antioquia, Medell\'in, Colombia}
\email{heriberto.rua@udea.edu.co}
\thanks{Corresponding author: Santiago Pineda Montoya (sapinedamo@unal.edu.co).}

\date{2 December 2026}

\begin{abstract}
The interleaving distance $d_I$ on merge trees is intrinsic, but the paths that realize it may pass through trees with many more leaves than their endpoints. For finite merge trees $T,S$ and an integer $k$ at least the number of leaves of either endpoint, let $d_k(T,S)$ be the infimum of the $d_I$-lengths of paths from $T$ to $S$ through trees with at most $k$ leaves. Every rectifiable path through trees with at most $k$ leaves can be replaced, without increasing its length or exceeding that capacity, by an explicit path with piecewise affine matrix entries determined by where an interleaving sends the leaves; consequently $d_k$ is an attained minimum of finitely many explicit thresholds, and a half-integer when all leaf and branching heights are integers. If $T$ and $S$ have $n$ and $m$ leaves, they are joined by a $d_I$-geodesic through trees with at most $n+m-1$ leaves, and $n+m-1$ cannot be lowered for any $n,m$; below this capacity $d_I\le d_k\le2d_I$, and the factor two is attained at every $k\ge2$. These results settle Conjectures~24 and~25 of Beers and Grindstaff, for the interleaving and for the bottleneck length. For canonical combs the whole capacity profile has a closed formula in terms of partial matchings of bars, which bounds $d_k$ from below for all trees with these barcodes; for strictly nested barcodes with distinct births and at least two finite bars, the closest-pair separation of the set of trees with that barcode is determined at every admissible capacity.
\end{abstract}

\maketitle

\section{Introduction}\label{sec:intro}

A merge tree records how connected components of sublevel sets appear and merge as the level increases; leaves represent component births. Morozov, Beketayev and Weber introduced the interleaving distance $d_I$ between merge trees and proved its stability under perturbations of the function~\cite{MBW13}. Gasparovic, Munch, Oudot, Turner, Wang and Wang proved that $d_I$ is intrinsic~\cite[Corollary~4.4]{GMOTWW25}. Beers and Grindstaff proved the existence of geodesics with at most $n+m$ leaves for endpoints with $n$ and $m$ leaves, and asked whether this capacity can be improved and whether a leaf bound can force longer paths~\cite[Theorem~23 and Conjectures~24--25]{BG26}. Both questions have sharp answers. Two trees with $n$ and $m$ leaves are joined by a shortest path through trees with at most $n+m-1$ leaves, and this number cannot be lowered for any $n,m$; under a smaller bound the least length can double, but it never more than doubles; and for every bound containing both endpoints the least length is given by an exact formula.

\subsection{Merge trees and leaf-constrained distances}\label{ssec:problem}
A \emph{finite merge tree} $U$ is a finite rooted tree with an unbounded ray attached at its root, together with a continuous height function $h_U$ that increases strictly towards the root and along the ray and is unbounded on the ray; trees are identified up to height-preserving homeomorphism \cite[Definition~1 and Section~2.1]{BG26} and~\cite[Definition~2]{GMOTWW25}. The notation $h$ without a subscript always means the height function of the tree containing its argument. A branch point is a point where at least two downward branches meet. The finitely many heights of leaves and branch points are called the \emph{critical heights}. Every point $u$ has an \emph{upward path}, the path that starts at $u$ and along which $h$ increases; it passes through the root and continues along the ray. A point $v$ is an \emph{ancestor} of $u$ if it lies on the upward path from $u$, and the \emph{least common ancestor} $\LCA(u,v)$ is the first point at which the upward paths of $u$ and $v$ meet. The \emph{leaves} are the points that are ancestors of no distinct point; for a merge tree they represent births of sublevel-set components.

For $\varepsilon\ge0$, an \emph{$\varepsilon$-interleaving} between merge trees $T$ and $S$ is a pair of continuous maps $\varphi:T\to S$ and $\psi:S\to T$ that preserve the ancestor relation, raise every height by exactly $\varepsilon$, and are such that $\psi\varphi$ and $\varphi\psi$ send every point to its ancestor $2\varepsilon$ higher. The \emph{interleaving distance} $d_I(T,S)$ is the infimum of such $\varepsilon$~\cite[Definitions~3--4]{MBW13}; it is attained~\cite[Lemma~3]{BG26} (Lemma~\ref{lem:E} also gives a finite formula).

For an integer $k\ge1$ let $\MT_k$ be the set of finite merge trees with at most $k$ leaves, and $\MT=\bigcup_{k\ge1}\MT_k$, with $\MT_0=\emptyset$, equipped with the metric $d_I$ (Corollary~\ref{cor:metric})~\cite[Definition~5]{BG26}; the bound $k$ is called the \emph{capacity}. Continuity refers to $d_I$ unless another metric is specified. The \emph{length} of a continuous path $\gamma:[t_-,t_+]\to\MT$ is
\[
 L_{d_I}(\gamma)=\sup\sum_{\nu=1}^{p}d_I\bigl(\gamma(t_{\nu-1}),\gamma(t_\nu)\bigr),
\]
the supremum over all subdivisions $t_-=t_0<t_1<\dots<t_p=t_+$~\cite[Definition~12]{GMOTWW25}. A path $\gamma$ is \emph{rectifiable} if its length is finite. For $T,S\in\MT_k$ the \emph{leaf-constrained distance}, denoted $\widehat{(d_I)}_k$ in \cite[Section~6.2]{BG26}, is
\[
 d_k(T,S)=\inf\bigl\{L_{d_I}(\gamma):\gamma\text{ a continuous path from }T\text{ to }S\text{ inside }\MT_k\bigr\}.
\]
The infimum of an empty family is $+\infty$. A path is at least as long as the distance between its endpoints, so $d_k\ge d_I$, and $d_k$ does not increase with $k$, because $\MT_k\subseteq\MT_{k+1}$. A path $\gamma:[0,L]\to\MT$ is a \emph{$d_I$-geodesic} if $d_I(\gamma(t),\gamma(t'))=|t-t'|$ for all $t,t'$; its length $L$ is then the distance between its endpoints, the least possible. Geodesics for other metrics are defined in the same way.

The \emph{barcode} $\Bars(U)$ of a merge tree $U$ is a multiset of intervals obtained by the elder rule: each leaf starts a bar at its height, and when two branches meet, the younger one, whose lowest leaf is higher, ends its bar at the meeting height. The branch of a lowest leaf never ends and gives the \emph{essential bar} $[s_0,\infty)$; every other leaf gives a \emph{finite bar} $[s,e)$, so a tree with $n$ leaves has $n$ bars. Ties in birth heights may be resolved in any fixed order without changing the barcode~\cite[Section~2.2, Definition~6 and Remark~2]{BG26}. The \emph{bottleneck distance} $d_B$ between two barcodes is the least $\varepsilon$ for which the finite bars can be partially matched so that matched bars have endpoints within $\varepsilon$ of each other, unmatched bars have length at most $2\varepsilon$, and the essential births are within $\varepsilon$ of each other~\cite[Definitions~7--8]{BG26}. The \emph{bottleneck length} of a path of merge trees is its length measured with $d_B$ of the barcodes instead of $d_I$. Beers and Grindstaff proved that every $d_I$-continuous path has the same interleaving and bottleneck lengths~\cite[Corollary~22]{BG26}, and stated two conjectures in version~2 of~\cite{BG26}. The following formulations use the notation above and assume nonempty finite merge trees.

\begin{conj}[{\cite[Conjecture~24]{BG26}}]
If $T$ and $S$ have $n$ and $m$ leaves, there is a path from $T$ to $S$ inside $\MT_{n+m-1}$ whose interleaving and bottleneck lengths equal $d_I(T,S)$, and the capacity $n+m-1$ cannot be lowered.
\end{conj}

\begin{conj}[{\cite[Conjecture~25]{BG26}}]
For every $k\ge2$ there are $T,S\in\MT_k$ with $d_k(T,S)>d_I(T,S)$.
\end{conj}

Conjecture~24 concerns the number of leaves that a shortest path needs, and Conjecture~25 the existence of a gap between $d_k$ and $d_I$. Neither predicts the size of the gap or the value of $d_k$ below the capacity $n+m-1$.

\subsection{Background}\label{ssec:background}
Agarwal, Fox, Nath, Sidiropoulos and Wang established hardness of approximating the Gromov--Hausdorff distance between metric trees to any factor strictly smaller than~$3$ unless $P=NP$~\cite[Theorem~3.3]{AFNSW18}. Farahbakhsh Touli and Wang explain that the hardness reduction also rules out a polynomial-time approximation of $d_I$ with a factor strictly smaller than~$3$ unless $P=NP$~\cite[Section~1]{TW22}, and give a fixed-parameter tractable algorithm for $d_I$ with a degree-bound parameter at the interleaving scale~\cite[Theorem~5]{TW22}. This parameter is not the leaf capacity $k$.

Merge trees with labelled points are conveniently described by matrices. The \emph{cophenetic matrix} of a finite list of points $u_\nu$ of a merge tree is the symmetric matrix with entries $h(\LCA(u_\nu,u_{\nu'}))$; its diagonal lists the heights of the points, and the cophenetic matrix of all the leaves determines the tree~\cite[Definitions~6--8 and Lemma~2.3]{GMOTWW25}. Munch and Stefanou identified the $\ell^\infty$-cophenetic metric with the interleaving metric in the category of phylogenetic trees with label-preserving morphisms~\cite[Corollary~2]{MS19}. Gasparovic et al.\ constructed labelled geodesics by matrix interpolation followed by reconstruction as a merge tree~\cite[Corollary~3.2]{GMOTWW25}, and related the unlabelled distance to the infimum over label pairs~\cite[Theorem~4.1]{GMOTWW25}. Cardona, Curry, Lam and Lesnick introduced the $\ell^p$-presentation distances, established their universality among distances stable under the $\ell^p$-norm on monotone cellular functions on a common regular cell complex, and identified the $p=\infty$ case with $d_I$~\cite{CCLL22}.

On the side of barcodes, algebraic stability for persistence modules~\cite{CdSGO16,BL15} implies the bottleneck lower bound for merge trees (Theorem~\ref{thm:stability}). A barcode need not determine its merge tree; the set of merge trees with a given barcode is its \emph{fibre}. Beers and Leygonie proved that continuous pointwise finite-dimensional functions on a geometric tree with a common finite barcode of degree zero are uniformly separated whenever their merge trees are nonisomorphic~\cite[Proposition~15]{BL25}. Related separation results for barcode fibres appear in~\cite{PGPR-B}. The capacity problem additionally asks for the least leaf bound admitting a geodesic and for the value of $d_k$ under smaller admissible bounds.

\subsection{Main results}\label{ssec:main}
Throughout, $T$ and $S$ are finite merge trees with $n$ and $m$ leaves. For an integer $p\ge0$ write $[p]=\{1,\dots,p\}$, so that $[0]=\emptyset$, and label the leaves as $x_1,\dots,x_n$ in $T$ and $y_1,\dots,y_m$ in $S$. Heights are arbitrary real numbers, several leaves may have the same height, branch points may have any degree, and $T$ and $S$ need not have the same barcode. $\|H\|_\infty$ denotes the entrywise matrix norm $\max_{u,v}|H_{uv}|$. Empty maxima are $0$ and empty minima are $+\infty$. The cophenetic matrices of the leaves,
\[
 M_{ii'}=h(\LCA(x_i,x_{i'}))\quad(i,i'\in[n]),\qquad N_{jj'}=h(\LCA(y_j,y_{j'}))\quad(j,j'\in[m]),
\]
determine $T$ and $S$, and every quantity in the main theorems is explicit in their entries.

Conversely, by the matrix representation of merge trees~\cite[Definitions~6--8 and Lemma~2.3]{GMOTWW25}, every real symmetric matrix $H=(H_{uv})$, indexed by a nonempty finite set of labels and satisfying $H_{uv}\ge\max\{H_{uu},H_{vv}\}$ and $H_{uv}\le\max\{H_{uw},H_{wv}\}$ for all labels $u,v,w$, is the cophenetic matrix of a label-generated merge tree $\cT(H)$ (every leaf is labelled), unique up to label- and height-preserving isomorphism: $\cT(H)$ consists of one upward ray for each label $u$, starting at height $H_{uu}$, and the rays of $u$ and $v$ are glued together from height $H_{uv}$ on (Section~\ref{ssec:copheneticdef}). The labelled points $u$ and $v$ are \emph{comparable}, one an ancestor of the other, exactly when $H_{uv}=\max\{H_{uu},H_{vv}\}$, and the number of leaves of $\cT(H)$ is the largest number of pairwise incomparable labels (Lemma~\ref{lem:antichain}). If a family of such matrices $H(t)$ on a fixed set of labels satisfies $\|H(t)-H(t')\|_\infty\le|t-t'|$, then $t\mapsto\cT(H(t))$ is a path of merge trees whose length is at most the length of its parameter interval (Lemma~\ref{lem:labelled}).

If $(\varphi,\psi)$ is an interleaving between $T$ and $S$, each point $\varphi(x_i)$ is an ancestor of some leaf $y_{\sigma(i)}$ of $S$, and each point $\psi(y_j)$ is an ancestor of some leaf $x_{\tau(j)}$ of $T$. Maps $\sigma:[n]\to[m]$ and $\tau:[m]\to[n]$ chosen in this way are called \emph{leaf maps} of $(\varphi,\psi)$, and, together with its parameter, they determine the interleaving. Conversely, let $\sigma:[n]\to[m]$ and $\tau:[m]\to[n]$ be arbitrary maps and $L\ge0$. Sending each leaf $x_i$ to the ancestor of $y_{\sigma(i)}$ at height $h(x_i)+L$, and each leaf $y_j$ to the ancestor of $x_{\tau(j)}$ at height $h(y_j)+L$, extends to an $L$-interleaving exactly when $L\ge E(\sigma,\tau)$. $E(\sigma,\tau)$ is the largest of $0$, of the differences $N_{\sigma(i)\sigma(i')}-M_{ii'}$ and $M_{\tau(j)\tau(j')}-N_{jj'}$, and of half the differences $M_{i,\tau\sigma(i)}-M_{ii}$ and $N_{j,\sigma\tau(j)}-N_{jj}$, over all $i,i'\in[n]$ and $j,j'\in[m]$ (equation~\eqref{eq:E}). Consequently $d_I(T,S)=\min_{\sigma,\tau}E(\sigma,\tau)$, a minimum over the $m^nn^m$ pairs of maps (Lemma~\ref{lem:E}).

Fix maps $\sigma,\tau$ and a number $L\ge E(\sigma,\tau)$. Let $(\varphi,\psi)$ be the $L$-interleaving just described. It pairs each leaf $x_i$ of $T$ with the point $\varphi(x_i)$ of $S$, and each leaf $y_j$ of $S$ with the point $\psi(y_j)$ of $T$; these $n+m$ pairs are labelled by the \emph{source labels} $i\in[n]$ and the \emph{target labels} $\bar j$, $j\in[m]$. The \emph{paired endpoint matrices} are the cophenetic matrices $A$ of the first points of the pairs, the points $x_i$ and $\psi(y_j)$ of $T$, and $B$ of the second points, the points $\varphi(x_i)$ and $y_j$ of $S$. Each entry of $A$ is the maximum of an entry of $M$ and of the heights $h(y_j)+L$ of the target labels involved, and each entry of $B$ the maximum of an entry of $N$ and of the heights $h(x_i)+L$ of the source labels involved (equation~\eqref{eq:AB}). The first points include all leaves of $T$, so $\cT(A)=T$; likewise $\cT(B)=S$, and corresponding entries of $A$ and $B$ differ by at most $L$. The \emph{max path} is the family of matrices
\[
 C(t)=\max\{A-t,\ B-L+t\},\qquad 0\le t\le L,
\]
with the maximum taken entry by entry. It starts at $C(0)=A$ and ends at $C(L)=B$; along it, the heights of the source labels increase at unit speed and those of the target labels decrease at unit speed, and the trees $\cT(C(t))$ form a path from $T$ to $S$ of length at most $L$ (Lemma~\ref{lem:maxpath}). For $k\ge\max(n,m)$, let $\Lambda_k(\sigma,\tau)$ be the infimum of $L\ge E(\sigma,\tau)$ for which every tree $\cT(C(t))$ along the max path built with this $L$ has at most $k$ leaves. Lemma~\ref{lem:threshold} shows that this least value exists and gives it explicitly, through halves, sums, maxima and minima of differences of entries of $M$ and $N$ (equation~\eqref{eq:Lambda}).

\begin{mainthm}[Normal form and exact formula]\label{thm:formula}
Let $k\ge\max(n,m)$. Every rectifiable path of length $L$ from $T$ to $S$ inside $\MT_k$ can be replaced by the max path, built with the same $L$, of some leaf maps $\sigma,\tau$ with $E(\sigma,\tau)\le L$; this max path also lies inside $\MT_k$. Consequently
\[
 d_k(T,S)=\min_{\sigma,\tau}\Lambda_k(\sigma,\tau),
\]
an attained minimum over finitely many pairs of maps, and a minimizing pair gives a path inside $\MT_k$ of length exactly $d_k(T,S)$, which is a geodesic for $d_k$. The value $d_k(T,S)$ belongs to an explicit set of at most $2n^2m^2$ numbers built from the entries of $M$ and $N$, and if all leaf and branching heights are integers, then $d_k(T,S)\in\frac12\Z$.
\end{mainthm}

The trees along a max path are presented by $n+m$ labels, so they never have more than $n+m$ leaves; for $k\ge n+m$ this gives $\Lambda_k=E$, and the formula reduces to $d_I=\min_{\sigma,\tau}E(\sigma,\tau)$. Theorem~\ref{thm:formula} reduces every question about leaf-constrained lengths to finite data and gives an exact algorithm (Section~\ref{ssec:algo}); it certifies, for example, the pair of three-leaf trees of Section~\ref{sec:example}, which have different barcodes and satisfy $d_3=17/2>5=d_I=d_4$. The same normal form gives the least capacity needed for a prescribed length (Remark~\ref{rem:profile}), and optimal paths can be chosen with critical heights in the range of the critical heights of $T$ and $S$ (Remark~\ref{rem:clip}).

An interleaving $(\varphi,\psi)$ with parameter $d_I(T,S)$ is called \emph{optimal}. The \emph{minimal points} of $\varphi(T)$ are the points of that image which are ancestors of no distinct point of that image. The image $\varphi(T)$ is the union of the upward paths starting at the finitely many points $\varphi(x_i)$, so its set of minimal points is finite and nonempty. Denote its cardinality by $\omega(\varphi)$ and that of the minimal points of $\psi(S)$ by $\omega(\psi)$. For an interleaving parameter $\delta=d_I(T,S)$, let $\xi_T$ and $\xi_S$ be the numbers of bars of $\Bars(T)$ and $\Bars(S)$, respectively, with length strictly greater than $2\delta$ (the essential bar has infinite length), and put $\xi=\max\{\xi_T,\xi_S\}$. A \emph{canonical comb} is a merge tree in which there is a distinguished lowest leaf such that the branch of every other leaf joins its upward path directly, without meeting another branch first. For a barcode $D=\{[s_0,\infty)\}\sqcup\{[s_i,e_i):i\in[n-1]\}$ with $s_0\le s_i<e_i$, the canonical comb $\Comb(D)$ has an essential ray starting at height $s_0$ and, for each $i\in[n-1]$, a branch starting at height $s_i$ attached directly to that ray at height $e_i$; its barcode is $D$.

\begin{mainthm}[Sharp geodesic capacity]\label{thm:capacity}
There is a $d_I$-geodesic from $T$ to $S$ inside $\MT_{n+m-1}$, so $d_k(T,S)=d_I(T,S)$ for $k\ge n+m-1$. If $(\varphi,\psi)$ is an optimal interleaving, the capacity improves to $n+m-\max\{\omega(\varphi),\omega(\psi)\}$; in particular a geodesic exists inside $\MT_{n+m-\xi}$. The capacity $n+m-1$ is sharp for every $n,m\ge1$. For $n=1$ or $m=1$ it equals $\max(n,m)$, the least capacity that contains $T$ and $S$; for $n,m\ge2$ and every $\delta>0$ there are canonical combs $T_n,S_m$ with $n$ and $m$ leaves such that
\[
 d_k(T_n,S_m)=\begin{cases}2\delta,&\max(n,m)\le k\le n+m-2,\\ \delta=d_I(T_n,S_m),&k\ge n+m-1.\end{cases}
\]
In particular $d_k>d_I$ occurs at every capacity $k\ge2$.
\end{mainthm}

The existence part gives the path asked for in Conjecture~24, and the family $T_n,S_m$ shows that its capacity is optimal for every pair of leaf counts, not only in the worst case. The refinement by $\omega$ gives a capacity bound from a single optimal interleaving. The long-bar estimate gives a bound expressed entirely in terms of the endpoint barcodes: each bar of $S$ longer than $2d_I(T,S)$ produces its own minimal point of $\varphi(T)$, and the symmetric statement applies to $T$ and $\psi(S)$. Conjecture~25 only asks for a strict inequality $d_k>d_I$; the gap is in fact at most a factor two.

\begin{mainthm}[Universal factor two]\label{thm:factortwo}
For every $k\ge\max(n,m)$,
\[
 d_I(T,S)\le d_k(T,S)\le 2\,d_I(T,S).
\]
More precisely, there is an explicit path from $T$ to $S$ of length at most $2d_I(T,S)$ whose trees have at most $n$ leaves on the first half of the path and at most $m$ leaves on the second half. For every $k\ge2$ the constant $2$ is optimal. Consequently $d_k$ and $d_I$ define the same topology on $\MT_k$ for every $k\ge1$; they are bi-Lipschitz equivalent with optimal constant $2$ for $k\ge2$, while $d_1=d_I$.
\end{mainthm}

Together with the identity of interleaving and bottleneck lengths~\cite[Corollary~22]{BG26}, Theorems~\ref{thm:capacity} and~\ref{thm:factortwo} answer both conjectures.

\begin{maincor}[Conjectures~24 and~25 of Beers and Grindstaff]\label{cor:conj}
Both conjectures hold, for the interleaving and for the bottleneck length.
\begin{enumerate}
\item If $T$ and $S$ have $n,m\ge1$ leaves, there is a path from $T$ to $S$ inside $\MT_{n+m-1}$ whose interleaving and bottleneck lengths both equal $d_I(T,S)$, and for every $n,m\ge1$ the capacity $n+m-1$ cannot be lowered.
\item For every $k\ge2$ and every $\delta>0$ there are $T,S\in\MT_k$ with $d_I(T,S)=\delta$ and $d_k(T,S)=2\delta$, and no $T,S\in\MT_k$ have $d_k(T,S)>2d_I(T,S)$.
\end{enumerate}
\end{maincor}

For canonical combs the whole capacity profile has a closed expression in terms of partial matchings of bars. Let $D$ be as above and $D'=\{[s'_0,\infty)\}\sqcup\{[s'_j,e'_j):j\in[m-1]\}$ a second barcode with $s'_0\le s'_j<e'_j$. A \emph{partial matching} $\mu$ is the graph of a bijection between a subset of $[n-1]$ and a subset of $[m-1]$; thus $(i,j)\in\mu$ denotes a matched pair, and $|\mu|$ is the number of such pairs. Its cost
\[
 c_\mu=\max\Bigl\{|s_0-s'_0|,\ \max_{(i,j)\in\mu}\max\{|s_i-s'_j|,|e_i-e'_j|\}\Bigr\}
\]
is the largest displacement of an endpoint of a matched bar, and $\pi_1\ge\pi_2\ge\cdots$ and $\pi'_1\ge\pi'_2\ge\cdots$ are the half-lengths $(e-s)/2$ of the finite bars of $D$ and of $D'$ left unmatched by $\mu$, in decreasing order, with $\pi_1=0$ (respectively $\pi'_1=0$) if no bar of $D$ (respectively $D'$) is left unmatched. For an integer $K\ge\max(n-1,m-1)$ put
\[
 \Theta_K(\mu)=\max\Bigl\{c_\mu,\ \pi_1,\ \pi'_1,\ \max_{i+j=K-|\mu|+1}(\pi_i+\pi'_j)\Bigr\},
\]
where the last maximum runs over actual unmatched bars in the two lists (not the zero convention for an empty list), that is, $1\le i\le n-1-|\mu|$ and $1\le j\le m-1-|\mu|$, and is $0$ if there are none; this is~\eqref{eq:Theta}.

\begin{mainthm}[Combs]\label{thm:combs}
For barcodes $D,D'$ as above and every $k\ge\max(n,m)$,
\[
 d_k\bigl(\Comb(D),\Comb(D')\bigr)=\min_\mu\Theta_{k-1}(\mu),
\]
where $\mu$ runs over partial matchings of the finite bars. For arbitrary trees $T,S$ with $\Bars(T)=D$ and $\Bars(S)=D'$, the same expression is a lower bound for $d_k(T,S)$. For two-leaf trees, $d_2$ is given by the closed formula~\eqref{eq:twoleaf}.
\end{mainthm}

A partial matching records which bars are moved onto bars of the other barcode and which are shrunk to a point and recreated. Along a path of length $L$ parametrized by arc length, an unmatched bar of $D$ of half-length $\pi$ cannot disappear before time $\pi$, and an unmatched bar of $D'$ of half-length $\pi'$ must have appeared by time $L-\pi'$. A comb with $k$ leaves has $k-1$ finite branches, and $|\mu|$ of them carry the matched bars. If $L<\pi_i+\pi'_j$ with $i+j=k-|\mu|$, then at some time the $i$ longest unmatched bars of $D$ and the $j$ longest unmatched bars of $D'$ are all present, and they do not fit into the remaining $k-1-|\mu|$ branches; this is the last term of $\Theta_{k-1}(\mu)$. For combs the capacity at which $d_k$ reaches $d_I$ can be smaller than $n+m-1$ (Example~\ref{ex:unequal}).

When $T$ and $S$ have the same barcode, the lower bound of Theorem~\ref{thm:combs} is $0$, and the whole cost of a leaf constraint comes from the way the branches are attached to one another. For a barcode $D$ let $\cF(D)=\{U\in\MT:\Bars(U)=D\}$ denote its fibre (a set of isomorphism classes). This fibre is finite: if $D$ has $r$ finite bars, a tree in the fibre has $r+1$ leaves with the prescribed births, and every off-diagonal leaf cophenetic entry belongs to the finite list of deaths. Thus only finitely many labelled matrices, and hence only finitely many trees, are possible. For $k$ at least the number of bars of $D$, let
\[
 \sep_k(D)=\min\{d_k(T,S):T,S\in\cF(D),\ T\not\cong S\}
\]
be the closest-pair separation of the fibre at capacity $k$, with the minimum of the empty set interpreted as $+\infty$. The fibre is large when the bars are nested, since each bar can then be attached to any longer bar containing it.

\begin{mainthm}[Nested fibres under a leaf bound]\label{thm:nested}
Let $D=\{[s_0,\infty)\}\sqcup\{[s_i,e_i):i\in[r]\}$ with $r\ge2$ and $s_0<s_1<\cdots<s_r<e_r<\cdots<e_1$. Put $\Delta_s=\min_{0\le i\le r-2}(s_{i+1}-s_i)$, $\Delta_e=\min_{1\le i\le r-1}(e_i-e_{i+1})$ and $\ell_*=e_r-s_r$. Then
\[
 \sep_{r+1}(D)=\min\{\Delta_s,\Delta_e,\ell_*\},\qquad \sep_k(D)=\min\{\Delta_s,\Delta_e,\ell_*/2\}\quad(k\ge r+2).
\]
\end{mainthm}

At capacity $r+1$ there is no spare leaf. In the proof of the lower bound, a path that loses a leaf pays at least $\ell_*$, whereas paths without a loss of leaves must pay a birth-gap or a death-gap cost to change the nested hierarchy. The direct reattachment of the youngest bar by shrinking and recreating it costs $\ell_*$ at this capacity; allowing one spare leaf permits the two operations to overlap and costs only $\ell_*/2$. For $D=\{[0,\infty),[1000,3000),[2000,2020)\}$ the fibre consists of two trees, which have $d_I=d_4=10$ and $d_3=20$ (Example~\ref{ex:nested3}).

\subsection{Method of proof}\label{ssec:method}
Paths are described by cophenetic matrices, and leaves are counted as sets of pairwise incomparable labels. For Theorem~\ref{thm:formula}, take a path inside $\MT_k$ and a fine subdivision of it. The interleavings between consecutive trees of the subdivision compose to an interleaving between $T$ and $S$, hence to leaf maps $\sigma,\tau$. Following the images of the leaves of $T$ and of $S$ into each intermediate tree gives, at each subdivision point, a cophenetic matrix that has the same diagonal as the max path and is at least as large entrywise; larger entries off the diagonal can only make more labels incomparable, so the max path has no more leaves than the given path (Proposition~\ref{thm:normal}). Finitely many pairs of leaf maps occur, so one pair serves for arbitrarily fine subdivisions, and continuity extends the bound from the subdivision points to all times. Along the max path, two labels are incomparable exactly when finitely many linear inequalities in $t$ and $L-t$ hold, which gives the explicit threshold $\Lambda_k$. For Theorem~\ref{thm:capacity}, one map of an optimal interleaving is modified, without changing its parameter, so that some leaf $x_i$ of $T$ and some leaf $y_j$ of $S$ satisfy $\sigma(i)=j$ and $\tau(j)=i$; these two labels stay comparable along the whole max path, so the $n+m$ labels give at most $n+m-1$ leaves. For Theorem~\ref{thm:factortwo}, a $d_I$-geodesic is pruned: at time $t$ every finite barcode interval of length at most $2\min\{t,d_I(T,S)-t\}$ disappears and the surviving finite barcode intervals are shortened, which leaves at most $n$ leaves on the first half and at most $m$ on the second, at the price of at most doubling the length. Theorems~\ref{thm:combs} and~\ref{thm:nested} combine bottleneck stability with chains of matchings of bars that follow each bar along a path, and with explicit max paths for bijective leaf maps.

\section{Merge trees, interleavings and leaf-constrained length}\label{sec:prelim}

Repeated heights and branch points of arbitrary degree are allowed. Edges carry their height parametrization, and no combinatorial structure is assigned to vertices of degree two.

\subsection{Finite merge trees}\label{ssec:mt}
The real-height ray model of \cite[Definition~1]{BG26} has no formal endpoint at infinity. The upward shift is the operation of \cite[Section~2]{MBW13}.
A \emph{finite merge tree} $U$ is a topological space obtained from a finite rooted tree by attaching one unbounded ray at the root, together with a continuous \emph{height function} $h:U\to\R$ that is strictly increasing along every nondegenerate edge towards the ray and unbounded above along the ray. Edges are parametrized by height, zero-length edges are contracted and vertices of degree two carry no structure; trees are considered up to height-preserving homeomorphism, called isomorphism. For points $u,v$ of the same tree write $u\preceq v$ if $v$ lies on the upward path from $u$, that is, if $v$ is an \emph{ancestor} of $u$; then $u$ is a \emph{descendant} of $v$, and $u$ is said to lie \emph{below} $v$ and $v$ \emph{above} $u$. Write $u\prec v$ if in addition $u\ne v$; the reversed symbols $\succeq,\succ$ have their usual meanings. Two points are \emph{comparable} if one of them is an ancestor of the other. The ancestors of a fixed point are totally ordered, with exactly one at each height above or equal to its height; in particular, two ancestors of the same point are comparable. For a real number $t\ge h(u)$ the unique ancestor of $u$ at height $t$ is denoted $u[t]$, and for $\vartheta\ge0$ put $u^{\vartheta}=u[h(u)+\vartheta]$ and $\shift_\vartheta(u)=u^\vartheta$. The \emph{least common ancestor} $\LCA(u,v)$ is the first point at which the upward paths of $u$ and $v$ meet; thus $u[t]=v[t]$ exactly for $t\ge h(\LCA(u,v))$. A point is a branch point exactly when it is the least common ancestor of two incomparable points; branch points may have any degree, since several downward branches can meet at the same point. A \emph{leaf} is a minimal point for $\preceq$; every point has a leaf below it, and there are finitely many leaves. The upward path of a leaf $x$ is also called the \emph{ray} of $x$. $\Lv(U)$ denotes the set of leaves and $\#\Lv(U)$ their number, a lowest leaf included.

A subset $X$ of a merge tree is \emph{upward closed} if it contains every ancestor of each of its points, and a \emph{minimal point} of $X$ is a point of $X$ with no descendant in $X$ other than itself. Two distinct minimal points of $X$ are incomparable, and no point lies below two of them, because two ancestors of the same point are comparable. If $X$ is the union of the upward paths of a nonempty finite family of points, then the minimal points of $X$ are among these points, every point of $X$ lies above a minimal point of $X$, and $X$, with the restricted height function, is a finite merge tree whose leaves are its minimal points (Section~\ref{ssec:copheneticdef}).

\subsection{Interleavings}\label{ssec:interleavings}
For $\varepsilon\ge0$, an \emph{$\varepsilon$-interleaving} between $T$ and $S$ is a pair of continuous maps $\varphi:T\to S$ and $\psi:S\to T$ that are \emph{ancestor-preserving}, that is, $u\preceq u'$ implies $\varphi(u)\preceq\varphi(u')$ and similarly for $\psi$, with
\[
 h(\varphi(u))=h(u)+\varepsilon,\quad h(\psi(v))=h(v)+\varepsilon,\quad \psi\varphi=\shift_{2\varepsilon},\quad \varphi\psi=\shift_{2\varepsilon}.
\]
The \emph{interleaving distance} $d_I(T,S)$ is the infimum of the parameters of interleavings. Juxtaposition of maps denotes composition, with the rightmost map applied first; the two occurrences of $\shift_{2\varepsilon}$ in the definition are the shifts on $T$ and $S$, respectively. The explicit ancestry condition follows from the usual continuous height-shift formulation. Indeed, parametrize the segment from $u$ to an ancestor $v$ by increasing height. A continuous map that adds a fixed constant to heights is injective on that segment, and its image is an arc with strictly increasing height. There is a unique simple arc between its endpoints in the target tree. If the endpoint were not an ancestor of the initial image, that arc would have to pass through their least common ancestor and then decrease in height, a contradiction. Thus it preserves ancestry. Attainment and the metric property are known~\cite[Lemmas~3--4]{BG26}; Lemma~\ref{lem:E} and Corollary~\ref{cor:metric} give direct proofs using finite leaf maps.

The composition principle is the one used in \cite[Lemma~1]{MBW13}. Shift commutation also permits enlargement of the interleaving parameter.

\begin{lemma}[Composition and enlargement]\label{lem:compose}
A continuous ancestor-preserving map $f$ that raises heights by a constant commutes with every upward shift. If $(\varphi_1,\psi_1)$ is an $\varepsilon_1$-interleaving between $T$ and $U$ and $(\varphi_2,\psi_2)$ an $\varepsilon_2$-interleaving between $U$ and $S$, then $(\varphi_2\varphi_1,\psi_1\psi_2)$ is an $(\varepsilon_1+\varepsilon_2)$-interleaving between $T$ and $S$. If $(\varphi,\psi)$ is an $\varepsilon$-interleaving and $\varepsilon'\ge\varepsilon$, then $(\shift_{\varepsilon'-\varepsilon}\varphi,\shift_{\varepsilon'-\varepsilon}\psi)$ is an $\varepsilon'$-interleaving.
\end{lemma}

\begin{proof}
If $f$ raises heights by $c$, both $f(u^\vartheta)$ and $f(u)^\vartheta$ are ancestors of $f(u)$ at height $h(u)+c+\vartheta$, hence equal. For the composition, the height increase is $\varepsilon_1+\varepsilon_2$ and
\[
 \psi_1\psi_2\varphi_2\varphi_1=\psi_1\shift_{2\varepsilon_2}\varphi_1=\shift_{2\varepsilon_2}\psi_1\varphi_1=\shift_{2(\varepsilon_1+\varepsilon_2)},
\]
and symmetrically $\varphi_2\varphi_1\psi_1\psi_2=\varphi_2\shift_{2\varepsilon_1}\psi_2=\shift_{2(\varepsilon_1+\varepsilon_2)}$. For the enlargement, each composite becomes $\shift_{2(\varepsilon'-\varepsilon)}\shift_{2\varepsilon}=\shift_{2\varepsilon'}$ by the commutation just proved.
\end{proof}

\subsection{Barcodes and bottleneck distance}\label{ssec:barcodes}
For $t\in\R$, put $U_{\le t}=\{u\in U:h(u)\le t\}$. Its connected components are precisely the sets $\{u\in U:u\preceq z\}$ indexed by the points $z$ of height $t$: every point of $U_{\le t}$ has a unique ancestor at height $t$, and two such points lie in the same connected component exactly when those ancestors agree. The \emph{component represented by $z$} is this set of descendants, and the components at height $t$ are the connected components of $U_{\le t}$. For points $u,v$ and $t\ge\max\{h(u),h(v)\}$, the components containing $u$ and $v$ coincide exactly when $t\ge h(\LCA(u,v))$. Thus, as the level increases, two previously distinct components merge at their least common ancestor. The \emph{barcode} $\Bars(U)$ is obtained by the elder rule: each leaf starts a component at its height; when components meet at a point, the component whose oldest leaf has the smallest height survives and each other component contributes a bar ending at the meeting height. Ties between equal heights are broken by any fixed order; the multiset of bars does not depend on the choice. The component of a globally lowest leaf gives the \emph{essential bar} $[s_0,\infty)$, and every other leaf gives a \emph{finite bar} $[s,e)$ with $s<e$; there is one bar per leaf, so $\#\Lv(U)$ equals the number of bars. The \emph{bottleneck distance} $d_B(D,D')$ between two such barcodes is the least $\varepsilon$ for which there is a partial bijection between their finite bars such that matched bars $[s,e),[s',e')$ satisfy $\max\{|s-s'|,|e-e'|\}\le\varepsilon$, unmatched finite bars $[s,e)$ satisfy $(e-s)/2\le\varepsilon$, and the essential births satisfy $|s_0-s'_0|\le\varepsilon$. The minimum exists because there are finitely many partial bijections, with repeated bars treated as separate occurrences. Fix for each tree a total elder order of its leaves, ordered first by height and then by an arbitrary tie-breaking order. Its first leaf is the \emph{essential leaf}, the other leaves are the \emph{finite leaves}, and the upward path of the essential leaf is the \emph{essential ray}. The \emph{branch} of a finite leaf is the part of its ray from the leaf to the point at the death height of its bar, and the branch of the essential leaf is the essential ray. A leaf is \emph{earlier}, or \emph{older}, than another if it precedes it in the elder order. At height $t$ each component has a unique eldest leaf, its \emph{elder representative}. At a merger precisely the oldest of the merging components survives; every other representative has its finite death there. This implies that the death of a nonessential leaf $x$ is the least height at which its component contains a strictly earlier leaf in the elder order, namely $\min_{y\text{ earlier than }x}h(\LCA(x,y))$. This height is strictly greater than $h(x)$, because the least common ancestor of two distinct leaves lies strictly above both; hence every finite bar has positive length. In particular the finite deaths, counted with multiplicity, are exactly the heights of mergers counted with multiplicity equal to the number of components lost. Changing the order of equal-height leaves cannot change the multiset of birth heights of components that die at any merger: the minimum of the births of the merging components survives and all remaining birth heights die. This also proves independence of the barcode from the tie-breaking order.

The following stability theorem is due to \cite[Theorem~3]{MBW13}; see also \cite[Theorem~9]{BG26}. Its algebraic proof identifies the elder-rule intervals, including birth ties, with an explicit interval decomposition.

\begin{theorem}[Bottleneck stability]\label{thm:stability}
For finite merge trees, $d_B(\Bars(T),\Bars(S))\le d_I(T,S)$.
\end{theorem}

\begin{proof}
Fix a field $\mathbb F$. For each height $t$ let $\mathbb V_t(U)$ be the free $\mathbb F$-vector space on the points of $U$ at height $t$. Write $\langle u\rangle_t$ for the basis vector belonging to the point $u$ of height $t$. For $t\le t'$ the structure map is $\langle u\rangle_t\mapsto\langle u[t']\rangle_{t'}$, extended linearly; the maps compose because $(u[t'])[t'']=u[t'']$ for $t\le t'\le t''$. This is a persistence module, in the sense of \cite[Section~2.1]{CdSGO16}; it is pointwise finite dimensional since every height-level point lies above a leaf and there are finitely many leaves. An \emph{interval module} has a one-dimensional vector space at each parameter in its interval, zero elsewhere, and identity structure maps within the interval~\cite[Section~2.4]{CdSGO16}. An \emph{interval decomposition} is an isomorphism to a direct sum of interval modules. The multiset of intervals in such a decomposition is called the \emph{interval barcode} of the module; it is independent of the decomposition by \cite[Theorem~2.7]{CdSGO16}. A decomposition exists for $\mathbb V(U)$ because it is pointwise finite dimensional~\cite[Theorem~2.8(2)]{CdSGO16}. The following explicit decomposition identifies its interval barcode with the elder-rule intervals.

Order the leaves by the total elder order just defined and let $x_0$ be the first leaf, with essential birth $s_0$. If $x\ne x_0$ has birth $s_x$ and death $e_x$, choose an earlier leaf $p_x$ satisfying $h(\LCA(x,p_x))=e_x$; the characterization of death proves existence and $h(p_x)\le s_x$. At $s_x\le t<e_x$ define
\[
 v_x(t)=\langle x[t]\rangle_t-\langle p_x[t]\rangle_t.
\]
For $t\ge s_0$ define $v_0(t)=\langle x_0[t]\rangle_t$. For $s_x\le t\le t'<e_x$, the structure map sends $v_x(t)$ to $v_x(t')$. At $t'\ge e_x$ its two basis vectors coincide, so the image is zero. The essential vector maps to the essential vector at all later heights. These assignments therefore define homomorphisms from the elder-rule interval modules into $\mathbb V(U)$.

At any height $t$, the components (equivalently the height-level points) have distinct elder representatives. The leaves whose intervals are alive at $t$ are exactly these representatives, including $x_0$ when $t\ge s_0$. Order the component basis vectors by their representatives. For each alive nonessential leaf $x$, the component of $p_x$ at height $t$ has representative earlier than $x$ and differs from the component of $x$, since $t<e_x$. Thus $v_x(t)$ is its own component basis vector minus an earlier basis vector. The change of basis from the component vectors to the vectors $v_0(t),v_x(t)$ is triangular with diagonal entries $1$ and hence invertible over $\mathbb F$. Below $s_0$ the module is zero. The direct sum of the interval homomorphisms is therefore an isomorphism at every parameter and commutes with every structure map. This proves that its barcode is exactly $\Bars(U)$, including simultaneous deaths and birth ties (compare \cite[Remark~2]{BG26}).

Now let $(\varphi,\psi)$ be an $\varepsilon$-interleaving of trees. At height $t$, extend the maps $u\mapsto\varphi(u)$ and $v\mapsto\psi(v)$ linearly to maps $\mathbb V_t(T)\to\mathbb V_{t+\varepsilon}(S)$ and $\mathbb V_t(S)\to\mathbb V_{t+\varepsilon}(T)$. They commute with the structure maps by Lemma~\ref{lem:compose}, and their two composites are the structure maps to height $t+2\varepsilon$ by the defining interleaving identities. This is precisely an algebraic $\varepsilon$-interleaving. The algebraic stability theorem for pointwise finite-dimensional modules, \cite[Theorem~6.4]{BL15}, gives a matching of their interval barcodes of cost at most $\varepsilon$; the essential bars must be matched, and the finite endpoint and deletion costs are the bottleneck costs of Section~\ref{ssec:barcodes}. Taking the infimum over $\varepsilon$ yields the assertion.
\end{proof}

\subsection{Length and the leaf constraint}\label{ssec:length}
The length $L_{d_I}(\gamma)$ of a path $\gamma:[t_-,t_+]\to\MT_k$, rectifiable paths and the distance $d_k$ are defined in Section~\ref{ssec:problem}, with the convention $\inf\emptyset=+\infty$; Theorem~\ref{thm:formula} shows that $d_k$ is finite on $\MT_k$. Length is additive on adjacent subintervals: refine any partition by their common endpoint (the triangle inequality does not decrease the sum), and in the reverse direction concatenate partitions whose sums approach the two suprema. It is invariant under continuous nondecreasing surjective reparametrization, since partitions can be pushed forward (deleting repetitions) and lifted using ordered preimages. It is at least the distance between the endpoints by the partition consisting of the endpoints alone. A geodesic of length $0$ is a constant map.

\section{Cophenetic presentations and leaf counts}\label{sec:coph}

A finite matrix presentation determines both the merge tree and its leaf count. Uniform bounds on matrix entries give interleavings of the represented trees.

\subsection{Cophenetic matrices}\label{ssec:copheneticdef}
A cophenetic matrix lists the heights of least common ancestors of finitely many labelled points. The cophenetic-vector construction for weighted phylogenetic trees, expressed in terms of depths from the root, is studied in \cite[Methods, Cophenetic vectors and Theorem~1]{CMRRS13}. The inequalities~\eqref{eq:coph} define the ultra matrices of \cite[Definition~6]{GMOTWW25}; its Definition~7 and Lemmas~2.1 and~2.3 identify them with induced matrices of leaf-covering labelled merge trees (Definition~3). An antecedent in terms of ultranetworks and treegrams is \cite[Theorem~6]{SCM16}, as noted in \cite[Lemma~2.3]{GMOTWW25}. The equivalent ray quotient permits coincident labels and labels at interior points. Let $\bL$ be a finite nonempty set. A real symmetric matrix $H=(H_{uv})_{u,v\in\bL}$ is a \emph{cophenetic matrix} if
\begin{equation}\label{eq:coph}
 H_{uv}\ge\max\{H_{uu},H_{vv}\},\qquad H_{uv}\le\max\{H_{uw},H_{wv}\}\qquad(u,v,w\in\bL).
\end{equation}
Write $\|H\|_\infty=\max_{u,v\in\bL}|H_{uv}|$ for the entrywise sup norm, not an operator norm. Matrix inequalities, maxima, addition of scalars and scalar functions applied to matrices are all entrywise. The tree $\cT(H)$ is the quotient of the disjoint union of the rays $\{(u,t):t\ge H_{uu}\}$, $u\in\bL$, by the relation $(u,t)\sim(v,t)$ if and only if $t\ge H_{uv}$, with height $t$; the second inequality in~\eqref{eq:coph} makes the relation transitive, and the first makes it compatible with the rays. Equip this quotient with the quotient topology. To see that it is a finite merge tree, sort the finitely many distinct values among the entries of $H$. On every open interval between consecutive values, the active rays and their equivalence classes are constant. Each class gives a single open edge. At each entry height, new rays may begin and existing classes may merge; a class can never split as height increases because the relation at height $t$ implies the relation at every higher height. Glue the edges at those heights using this nesting of classes. Above the greatest entry all rays form one common ray. The resulting finite graph with the common ray is connected; it has no cycle, since each vertex has exactly one upward continuation and a cycle would have a lowest point with two different upward continuations. Parametrization by height identifies this graph with the ray quotient (on each of the finitely many closed bounded ray segments and on the terminal ray the identifications agree). Contract any zero-length edges. This gives the required topology and height function. The label $u$ also denotes the point $[(u,H_{uu})]$. Every leaf of $\cT(H)$ is a label: a point that is not a label is strictly above the initial point of one of its representatives. Labels may coincide or lie at interior points. Conversely, for a nonempty finite list $(u_\nu)$ of points of a merge tree $U$, the matrix $H_{\nu\nu'}=h(\LCA(u_\nu,u_{\nu'}))$ is cophenetic: a common ancestor of two points is at least as high as each of them, and the ancestor of $u_{\nu''}$ at height $\max\{H_{\nu\nu''},H_{\nu''\nu'}\}$ is a common ancestor of $u_\nu$ and $u_{\nu'}$. Moreover $\cT(H)$ is isomorphic to the union of the upward paths of the listed points. Indeed, send $(\nu,t)$ to $u_\nu[t]$; two points on these rays have equal images exactly when they have the same height $t$ with $t\ge h(\LCA(u_\nu,u_{\nu'}))=H_{\nu\nu'}$. The map descends to a bijection respecting heights and is a homeomorphism on the finitely many height-parametrized edges and the terminal ray. The union equals $U$ whenever every leaf of $U$ is listed. Conversely the quotient has least common ancestor of labels $u,v$ at height $H_{uv}$, since this is exactly their first identification height. This proves existence and uniqueness of the labelled presentation. If the labelled points are pairwise distinct leaves, then $H_{uv}>\max\{H_{uu},H_{vv}\}$ for $u\neq v$.

\begin{lemma}[Operations on cophenetic matrices]\label{lem:operations}
If $H$ is cophenetic, so is $H+c$ for every real $c$. If $H,H'$ are cophenetic on the same label set, so is their entrywise maximum $\max\{H,H'\}$. If $q:\R\to\R$ is nondecreasing, the entrywise image $q(H)$ is cophenetic.
\end{lemma}

\begin{proof}
Translation and nondecreasing maps preserve both inequalities in~\eqref{eq:coph}. For the maximum, the diagonal inequality is immediate and
\[
 \max\{H_{uv},H'_{uv}\}\le\max\{H_{uw},H_{wv},H'_{uw},H'_{wv}\}=\max\bigl\{\max\{H_{uw},H'_{uw}\},\max\{H_{wv},H'_{wv}\}\bigr\}.\qedhere
\]
\end{proof}

\subsection{Leaf counts}\label{ssec:leafcounts}
The number of leaves of a presented tree can be read from strict inequalities between entries, which is what makes the leaf constraint tractable.

\begin{lemma}[Leaves as antichains]\label{lem:antichain}
The number of leaves of $\cT(H)$ is the largest cardinality of a set $Q\subseteq\bL$ with
\begin{equation}\label{eq:incomparable}
 H_{uv}>\max\{H_{uu},H_{vv}\}\qquad(u,v\in Q,\ u\neq v).
\end{equation}
Consequently, if $H,H'$ are cophenetic on $\bL$, have the same diagonal and $H\le H'$ entrywise, then $\#\Lv(\cT(H))\le\#\Lv(\cT(H'))$.
\end{lemma}

\begin{proof}
Two labelled points $u,v$ are comparable for $\preceq$ if and only if their least common ancestor is the higher of the two, that is $H_{uv}=\max\{H_{uu},H_{vv}\}$; so~\eqref{eq:incomparable} says that $Q$ is an antichain. Choosing one label at each leaf gives an antichain whose size is the number of leaves. Conversely, distinct points of an antichain have disjoint sets of leaves below them, and choosing one leaf below each point injects the antichain into the set of leaves. If the diagonals agree and $H\le H'$, every strict inequality~\eqref{eq:incomparable} for $H$ holds for $H'$, so antichains of $H$ are antichains of $H'$.
\end{proof}

\subsection{Stability of a labelled presentation}\label{ssec:labelledstab}
A uniform bound between two matrices on the same labels bounds the unlabelled interleaving distance of the presented trees. This is the inequality implicit in \cite[Definition~11, Theorem~4.1]{GMOTWW25}; the ray-quotient presentation also gives a direct proof and a continuity bound for matrix paths.

\begin{lemma}[Labelled stability]\label{lem:labelled}
For cophenetic matrices $H,H'$ on the same label set, $d_I(\cT(H),\cT(H'))\le\|H-H'\|_\infty$.
\end{lemma}

\begin{proof}
Let $\varepsilon=\|H-H'\|_\infty$. A point of $\cT(H)$ is represented by $(u,t)$ with $t\ge H_{uu}$. Define $\varphi([(u,t)])=[(u,t+\varepsilon)]$. Since $H'_{uu}\le H_{uu}+\varepsilon\le t+\varepsilon$, the image exists. If $(u,t)\sim(v,t)$, then $H_{uv}\le t$ and $H'_{uv}\le H_{uv}+\varepsilon\le t+\varepsilon$, so the two proposed images represent the same point. On each source ray this assignment is a continuous height translation followed by the target quotient map. By the definition of the quotient topology it descends to a continuous map. It preserves the ancestor relation because upward motion can be represented on a single ray, and raises heights by $\varepsilon$.

Exchanging $H$ and $H'$ gives a continuous ancestor-preserving map $\psi([(u,t)])=[(u,t+\varepsilon)]$ in the reverse direction. On a representative $(u,t)$ the composition $\psi\varphi$ gives $[(u,t+2\varepsilon)]$, the unique ancestor $2\varepsilon$ higher in $\cT(H)$. The reverse composition has the identical description in $\cT(H')$. Thus the pair is an $\varepsilon$-interleaving. The construction works for coincident and interior labels because all statements refer to quotient classes, rather than to distinct vertices.
\end{proof}

\section{Finite leaf maps and paired endpoint matrices}\label{sec:leafmaps}

At a fixed interleaving parameter, the two maps are determined by their values on the respective leaves; enumerating leaf maps was already proposed in \cite[Section~6]{MBW13}, and the leaf representation is also discussed in \cite[Section~2]{AFNSW18}. Two maps between the finite leaf sets record the representatives. Directional and composition inequalities characterize the resulting interleaving and determine its paired endpoint matrices.

\subsection{The finite formula for the interleaving distance}\label{ssec:finiteformula}
From now on $x_1,\dots,x_n$ are the leaves of $T$ and $y_1,\dots,y_m$ the leaves of $S$, and
\[
 M_{ii'}=h(\LCA(x_i,x_{i'})),\quad a_i=M_{ii},\qquad N_{jj'}=h(\LCA(y_j,y_{j'})),\quad b_j=N_{jj}.
\]
No order on the leaf heights is assumed and equal heights are allowed. When a lowest leaf plays a special role, namely for the combs of Sections~\ref{sec:sharp} and~\ref{sec:combs} and the nested barcodes of Section~\ref{sec:nested}, the leaves are indexed by $0,\dots,n-1$ instead, with $0$ a lowest leaf, and leaf maps take values in these index sets. For maps $\sigma:[n]\to[m]$ and $\tau:[m]\to[n]$ put
\begin{equation}\label{eq:E}
\begin{split}
 E(\sigma,\tau)=\max\Bigl\{&0,\ \max_{i,i'}\bigl(N_{\sigma(i)\sigma(i')}-M_{ii'}\bigr),\ \max_{j,j'}\bigl(M_{\tau(j)\tau(j')}-N_{jj'}\bigr),\\
 &\tfrac12\max_i\bigl(M_{i,\tau\sigma(i)}-a_i\bigr),\ \tfrac12\max_j\bigl(N_{j,\sigma\tau(j)}-b_j\bigr)\Bigr\}.
\end{split}
\end{equation}
The second and third terms are the \emph{forward} and \emph{reverse directional} terms, and the last two the \emph{composition} terms; the directional terms include the diagonal pairs $i=i'$ and $j=j'$, which compare leaf heights, $b_{\sigma(i)}-a_i$ and $a_{\tau(j)}-b_j$. As in Section~\ref{ssec:main}, maps $\sigma,\tau$ with $y_{\sigma(i)}\preceq\varphi(x_i)$ and $x_{\tau(j)}\preceq\psi(y_j)$ for all $i,j$ are called \emph{leaf maps} of an interleaving $(\varphi,\psi)$ between $T$ and $S$.

This finite-map minimization differs from the minimization over common labellings in \cite[Theorem~4.1]{GMOTWW25}. Its minimum is attained because there are finitely many pairs of maps.

\begin{lemma}[Exact endpoint interleavings]\label{lem:E}
For $L\ge0$ the rules $\varphi([(i,t)])=[(\sigma(i),t+L)]$ and $\psi([(j,t)])=[(\tau(j),t+L)]$ define an $L$-interleaving between $T=\cT(M)$ and $S=\cT(N)$ if and only if $L\ge E(\sigma,\tau)$. Every interleaving has leaf maps and is of this form for any of them. Hence $d_I(T,S)=\min_{\sigma,\tau}E(\sigma,\tau)$, the minimum over $m^nn^m$ pairs is attained, and $d_I$ is attained by an interleaving.
\end{lemma}

\begin{proof}
For clarity, use the leaf-ray presentations of $T$ and $S$ of Section~\ref{ssec:copheneticdef}; write $[(i,t)]_T$ and $[(j,t)]_S$ for their points. Consider the proposed rule $[(i,t)]_T\mapsto[(\sigma(i),t+L)]_S$. It is defined for every $t\ge a_i$ if and only if $b_{\sigma(i)}\le a_i+L$. Two source rays with indices $i,i'$ are identified exactly at heights $t\ge M_{ii'}$. For the rule to respect these identifications for all such $t$ it is necessary and sufficient that $N_{\sigma(i)\sigma(i')}\le M_{ii'}+L$: sufficiency follows from $t\ge M_{ii'}$, and necessity follows by taking $t=M_{ii'}$, which exists on both source rays. The diagonal case of the same inequality is exactly $b_{\sigma(i)}\le a_i+L$. These are precisely the forward directional inequalities in~\eqref{eq:E}. When they hold, the maps on individual rays are continuous and respect identifications; hence they induce a continuous map on the quotient. Motion up a source ray maps to motion up the corresponding target ray, so the map preserves ancestry and raises height by $L$.

The reverse rule $[(j,t)]_S\mapsto[(\tau(j),t+L)]_T$ is defined, continuous and well defined on the quotient exactly under $M_{\tau(j)\tau(j')}\le N_{jj'}+L$ for all $j,j'$, including the diagonal. With both directional families satisfied, the composition on $[(i,t)]_T$ has representative $(\tau\sigma(i),t+2L)$. This equals $[(i,t+2L)]_T$ exactly when $M_{i,\tau\sigma(i)}\le t+2L$. Requiring this for every $t\ge a_i$ is equivalent to the single inequality $M_{i,\tau\sigma(i)}-a_i\le2L$. Likewise the other composition agrees with the upward $2L$-shift exactly when $N_{j,\sigma\tau(j)}-b_j\le2L$ for all $j$. These four families, together with $L\ge0$, are equivalent to $L\ge E(\sigma,\tau)$.

Conversely, suppose an $L$-interleaving $(\varphi,\psi)$ is given. For each leaf $x_i$ choose a leaf $y_{\sigma(i)}$ below $\varphi(x_i)$; for each leaf $y_j$ choose a leaf $x_{\tau(j)}$ below $\psi(y_j)$. These choices are possible because every point lies above a leaf. The point $\varphi(x_i)$ is exactly the ancestor of $y_{\sigma(i)}$ at height $a_i+L$. If $t\ge a_i$, ancestry and the prescribed height increase force $\varphi(x_i[t])=y_{\sigma(i)}[t+L]$; the same argument yields $\psi(y_j[t])=x_{\tau(j)}[t+L]$ for $t\ge b_j$. Every point is on a leaf ray, so these rules recover the entire interleaving for every admissible choice of leaf representatives. Thus its parameter satisfies the four families already proved necessary. Conversely every pair of finite maps yields an interleaving at its finite nonnegative cost $E(\sigma,\tau)$, since $M,N$ have finite entries. There are $m^n$ choices for $\sigma$ and $n^m$ for $\tau$; taking the minimum of their finite costs gives the infimum in the definition of $d_I$, and the pair attaining this minimum yields an optimal interleaving.
\end{proof}

\begin{corollary}[The interleaving metric]\label{cor:metric}
$d_I$ is a finite metric on isomorphism classes of finite merge trees.
\end{corollary}

\begin{proof}
Finiteness follows from Lemma~\ref{lem:E}, symmetry from exchanging the two maps, and the triangle inequality from Lemma~\ref{lem:compose} applied to attaining interleavings. If $d_I(T,S)=0$, an attaining $0$-interleaving consists of height-preserving maps whose composites are identities, that is, mutually inverse isomorphisms; conversely an isomorphism and its inverse form a $0$-interleaving.
\end{proof}

\subsection{Long pendants force leaf bijections}\label{ssec:pendants}
Rigidity of interleavings when all edges are long was established in \cite[Lemmas~5.2--5.3]{AFNSW18}. The hypothesis that every finite bar is longer than twice the interleaving parameter suffices for leaf rigidity; the resulting leaf bijections control changes in the cophenetic matrix. In a tree with at least two leaves, the \emph{pendant} of a leaf $x$ is the segment from $x$ to the first branch point above it, and its length is the height difference.

\begin{lemma}[Pendant lengths]\label{lem:pendant}
If $U$ has at least two leaves, every pendant of $U$ is at least as long as the shortest finite bar of $\Bars(U)$.
\end{lemma}

\begin{proof}
Let $x$ be a leaf and $z$ the first branch point above it. Below $z$, the component represented by the ray of $x$ has no other leaf in it (it need not be a singleton as a topological subspace), so $x$ is its elder representative. Since $z$ is a branch point, at least one other component meets it at $z$. Either the component of $x$ dies at $z$, and the bar of $x$ has length $h(z)-h(x)$, or it survives. In the second case $x$ is earlier than the elder representative $y$ of every other component meeting at $z$, so $h(y)\ge h(x)$, and the bar of such a leaf $y$ ends at $z$ and has length $h(z)-h(y)\le h(z)-h(x)$. In both cases some finite bar is no longer than the pendant of $x$.
\end{proof}

\begin{lemma}[Long-pendant rigidity]\label{lem:longpendant}
Let $(\varphi,\psi)$ be an $\varepsilon$-interleaving between $T$ and $S$ and suppose every finite bar of $\Bars(T)$ and of $\Bars(S)$ is longer than $2\varepsilon$. Choose leaves $y_{\sigma(i)}\preceq\varphi(x_i)$ and $x_{\tau(j)}\preceq\psi(y_j)$. Then $\sigma$ and $\tau$ are mutually inverse bijections, $n=m$, and
\[
 |a_i-b_{\sigma(i)}|\le\varepsilon,\qquad |M_{ii'}-N_{\sigma(i)\sigma(i')}|\le\varepsilon\qquad(i,i'\in[n]).
\]
\end{lemma}

\begin{proof}
If $n\ge2$, the pendant of $x_i$ is longer than $2\varepsilon$ by Lemma~\ref{lem:pendant}, so $x_i^{2\varepsilon}$ lies on it and $x_i$ is the only leaf below it; if $n=1$ the same holds trivially. The relation $y_{\sigma(i)}\preceq\varphi(x_i)$ implies $\psi(y_{\sigma(i)})\preceq\psi\varphi(x_i)=x_i^{2\varepsilon}$, so the only leaf below $\psi(y_{\sigma(i)})$ is $x_i$ and $\tau\sigma(i)=i$. Symmetrically $\sigma\tau(j)=j$. The forward directional conditions of Lemma~\ref{lem:E} give $b_{\sigma(i)}\le a_i+\varepsilon$ and $N_{\sigma(i)\sigma(i')}\le M_{ii'}+\varepsilon$; the reverse conditions applied to $\sigma(i),\sigma(i')$ and $\tau\sigma=\mathrm{id}$ give the opposite inequalities.
\end{proof}

\subsection{Paired labels}\label{ssec:paired}
A single interleaving supplies a common labelling of both trees whose two cophenetic matrices are uniformly close. This is related to the common-labelling construction of \cite[Theorem~4.1 and Lemmas~4.2--4.3]{GMOTWW25}. Pairs formed from both interleaving maps are compatible with the diagonal motion of the max path.

\begin{lemma}[Paired-label distortion]\label{lem:paired}
Let $(\varphi,\psi)$ be an $\varepsilon$-interleaving between $U$ and $V$. Take a finite list of pairs of points, each of the form $(u,\varphi(u))$ or $(\psi(v),v)$, and let $A$ and $B$ be the cophenetic matrices of the first and of the second coordinates. Then $\|A-B\|_\infty\le\varepsilon$.
\end{lemma}

\begin{proof}
For each listed pair $(u,v)$, $\varphi(u)$ is an ancestor of $v$ and $\psi(v)$ is an ancestor of $u$: for $(u,\varphi(u))$ the first relation is an equality and $\psi\varphi(u)=u^{2\varepsilon}\succeq u$; for $(\psi(v),v)$ the roles are exchanged. If $z=\LCA(u,u')$ for two first coordinates, $\varphi(z)$ is an ancestor of both corresponding second coordinates and has height $h(z)+\varepsilon$, so $B\le A+\varepsilon$ entrywise; applying $\psi$ to least common ancestors in $V$ gives $A\le B+\varepsilon$.
\end{proof}

Fix maps $\sigma,\tau$ and $L\ge E(\sigma,\tau)$, and let $(\varphi,\psi)$ be the $L$-interleaving of Lemma~\ref{lem:E}. The \emph{paired labels} are the $n+m$ pairs
\begin{equation}\label{eq:pairs}
 (x_i,\varphi(x_i))\quad(i\in[n]),\qquad (\psi(y_j),y_j)\quad(j\in[m]).
\end{equation}
Their index set is $\bL_{n,m}=[n]\sqcup\overline{[m]}$, the source labels $i$ and the target labels $\bar j$ of Section~\ref{ssec:main}. The cophenetic matrices of the first and second coordinates are $A=A^{\sigma,\tau,L}$ and $B=B^{\sigma,\tau,L}$:
\begin{equation}\label{eq:AB}
\begin{aligned}
 A_{ii'}&=M_{ii'}, & B_{ii'}&=\max\{N_{\sigma(i)\sigma(i')},a_i+L,a_{i'}+L\},\\
 A_{\bar j\bar j'}&=\max\{M_{\tau(j)\tau(j')},b_j+L,b_{j'}+L\}, & B_{\bar j\bar j'}&=N_{jj'},\\
 A_{i\bar j}&=\max\{M_{i,\tau(j)},b_j+L\}, & B_{i\bar j}&=\max\{N_{\sigma(i),j},a_i+L\}.
\end{aligned}
\end{equation}
In particular $A_{\bar j\bar j}=b_j+L$ and $B_{ii}=a_i+L$, because $a_{\tau(j)}\le b_j+L$ and $b_{\sigma(i)}\le a_i+L$ by the diagonal directional conditions. Indeed $\psi(y_j)$ is the point of height $b_j+L$ on the ray of $x_{\tau(j)}$, and the least common ancestor of $x_i$ with it has height $\max\{M_{i\tau(j)},b_j+L\}$; the other entries are computed in the same way. The first coordinates include every leaf of $T$ and the second every leaf of $S$, so $\cT(A)=T$, $\cT(B)=S$, and Lemma~\ref{lem:paired} gives $\|A-B\|_\infty\le L$. For fixed $L$, the matrices $A,B$ depend only on $\sigma,\tau$. In particular, for two target labels the first-coordinate points are ancestors of $x_{\tau(j)},x_{\tau(j')}$ at heights $b_j+L,b_{j'}+L$. Their common ancestors begin exactly at the largest of these two heights and $M_{\tau(j)\tau(j')}$; this gives $A_{\bar j\bar j'}$. For two source labels the identical calculation in $S$ gives $B_{ii'}$. For a mixed pair in $S$ the required height is the largest of $N_{\sigma(i),j}$ and $a_i+L$, which gives $B_{i\bar j}$. The remaining pure blocks $A_{ii'}$ and $B_{\bar j\bar j'}$ are the leaf matrices themselves. This accounts for all entries, including diagonals and repeated labels.

\section{A normal form for arbitrary rectifiable paths}\label{sec:normal}

The central reduction replaces an arbitrary path by an explicit one built from the paired matrices, the max path, which never needs more leaves or more length than the path it replaces.

\subsection{The max path}\label{ssec:maxpath}
Unlike the linearly interpolated presentations of \cite[Corollary~3.2]{GMOTWW25}, the max path moves every source label up at unit speed and every target label down at unit speed. With $A,B$ as in~\eqref{eq:AB}, define, entrywise,
\begin{equation}\label{eq:maxpath}
 C(t)=C^{\sigma,\tau,L}(t)=\max\{A-t,\ B-L+t\},\qquad 0\le t\le L.
\end{equation}
The matrices $A,B$ are those built with the same parameter $L$; they are not held fixed when $L$ varies.

\begin{lemma}[Properties of the max path]\label{lem:maxpath}
Each $C(t)$ is cophenetic, $C(0)=A$, $C(L)=B$, $\|C(t)-C(t')\|_\infty\le|t-t'|$, and the diagonal entries are
\begin{equation}\label{eq:diag}
 C_{ii}(t)=a_i+t,\qquad C_{\bar j\bar j}(t)=b_j+L-t.
\end{equation}
Hence $t\mapsto\cT(C(t))$ is a $1$-Lipschitz path from $T$ to $S$ of length at most $L$.
\end{lemma}

\begin{proof}
$C(t)$ is cophenetic by Lemma~\ref{lem:operations}. The bound $\|A-B\|_\infty\le L$ implies $B-L\le A$ and $A-L\le B$, giving $C(0)=A$ and $C(L)=B$. Each entry is the maximum of affine functions of slopes $-1$ and $+1$, hence $1$-Lipschitz. For a source label, $C_{ii}(t)=\max\{a_i-t,a_i+L-L+t\}=a_i+t$, and for a target label $C_{\bar j\bar j}(t)=\max\{b_j+L-t,b_j-L+t\}=b_j+L-t$. Lemma~\ref{lem:labelled} gives the Lipschitz bound in $d_I$, and the length bound follows from the definition of length. For $L=0$ the path is constant.
\end{proof}

\subsection{The normal form}\label{ssec:normalform}
The diagonal identity~\eqref{eq:diag} is what allows Lemma~\ref{lem:antichain} to transfer the leaf bound from an arbitrary path to the max path.

\begin{proposition}[Normal form]\label{thm:normal}
Let $\gamma$ be a rectifiable path from $T$ to $S$ inside $\MT_k$, of length $L$. There are maps $\sigma,\tau$ with $E(\sigma,\tau)\le L$ such that $\cT(C^{\sigma,\tau,L}(t))\in\MT_k$ for every $t\in[0,L]$.
\end{proposition}

\begin{proof}
\emph{Step 0: reduction to $1$-Lipschitz paths.} An affine change of parameter, which does not change the length, gives a path $\gamma_0:[0,1]\to\MT_k$ with the same length and image. For $\varsigma\in[0,1]$ put $\ell(\varsigma)=L_{d_I}(\gamma_0|_{[0,\varsigma]})$. Additivity of length shows that $\ell$ is nondecreasing with $\ell(0)=0$ and $\ell(1)=L$, and that $\ell(\varsigma')-\ell(\varsigma)$ is the length of $\gamma_0|_{[\varsigma,\varsigma']}$ for $\varsigma\le\varsigma'$. To see that $\ell$ is continuous from the left at $\varsigma>0$, let $0=\varsigma_0<\dots<\varsigma_J=\varsigma$ be a partition of $[0,\varsigma]$. Replacing $\varsigma_J$ by $\varsigma'\in(\varsigma_{J-1},\varsigma)$ gives a partition of $[0,\varsigma']$ whose sum differs from that of the given partition by at most $d_I(\gamma_0(\varsigma'),\gamma_0(\varsigma))$, by the triangle inequality, and this distance tends to $0$ as $\varsigma'\uparrow\varsigma$. So $\lim_{\varsigma'\uparrow\varsigma}\ell(\varsigma')$, which exists and is at most $\ell(\varsigma)$ because $\ell$ is nondecreasing, is at least the sum of every partition of $[0,\varsigma]$, hence equal to $\ell(\varsigma)$. Applying this to the reversed path and using additivity gives continuity from the right. Hence $\ell$ is continuous and maps $[0,1]$ onto $[0,L]$. If $\ell(\varsigma)=\ell(\varsigma')$ with $\varsigma<\varsigma'$, the subarc on $[\varsigma,\varsigma']$ has length zero and is constant. So $\gamma(\ell(\varsigma))=\gamma_0(\varsigma)$ is a well-defined map $\gamma:[0,L]\to\MT_k$ with the same image and endpoints, and
\[
 d_I\bigl(\gamma(\ell(\varsigma)),\gamma(\ell(\varsigma'))\bigr)\le L_{d_I}\bigl(\gamma_0|_{[\varsigma,\varsigma']}\bigr)=\ell(\varsigma')-\ell(\varsigma)\qquad(\varsigma\le\varsigma'),
\]
because a path is at least as long as the distance between its endpoints. Thus $\gamma$ is $1$-Lipschitz, in particular continuous. Use this parametrization for $\gamma$. If $L=0$, then $T=S$, Lemma~\ref{lem:E} gives maps with $E(\sigma,\tau)=0$, and $C^{\sigma,\tau,0}(0)=A$ presents $T\in\MT_k$. Assume $L>0$.

\emph{Step 1: grids.} For an integer $p\ge1$ put $\eta=L/p$ and $t_\nu=\nu\eta$. Choose concrete representatives of the isomorphism classes at the finitely many grid points (with the prescribed representatives of $T,S$ at the ends); the intervening maps are between those representatives. Consecutive trees satisfy $d_I(\gamma(t_\nu),\gamma(t_{\nu+1}))\le\eta$, so Lemmas~\ref{lem:E} and~\ref{lem:compose} give an $\eta$-interleaving $(\varphi_\nu,\psi_\nu)$ between them. Composing these (Lemma~\ref{lem:compose}) gives an $L$-interleaving $(\varphi^{(p)},\psi^{(p)})$ between $T$ and $S$. At a grid time $t=t_\nu$ write $(f,g)$ for the composite of the first $\nu$ of these interleavings, an interleaving between $T$ and $\gamma(t)$ of parameter $t$, and $(f',g')$ for the composite of the remaining $p-\nu$, an interleaving between $\gamma(t)$ and $S$ of parameter $L-t$; an empty composite is the pair of identity maps. Then $\varphi^{(p)}=f'f$ and $\psi^{(p)}=gg'$.

\emph{Step 2: a dominating matrix at each grid time.} In $\gamma(t)$ consider the $n+m$ points $f(x_i)$ and $g'(y_j)$, indexed by $\bL_{n,m}$, and let $H_t$ be their cophenetic matrix. By Section~\ref{ssec:copheneticdef}, $\cT(H_t)$ is isomorphic to the union $X_t$ of the upward paths of these points, whose leaves are the minimal points of $X_t$. Distinct minimal points of $X_t$ are incomparable, so they have disjoint sets of leaves of $\gamma(t)$ below them, and choosing one such leaf for each of them is injective. Hence $\#\Lv(\cT(H_t))\le\#\Lv(\gamma(t))\le k$. Let $A^{(p)}$ and $B^{(p)}$ be the cophenetic matrices of the first and of the second coordinates of the pairs $(x_i,\varphi^{(p)}(x_i))$, $i\in[n]$, and $(\psi^{(p)}(y_j),y_j)$, $j\in[m]$. Lemma~\ref{lem:paired} applied to the pairs $(x_i,f(x_i))$ and $(g(g'(y_j)),g'(y_j))$ for $(f,g)$, and to the pairs $(f(x_i),f'f(x_i))$ and $(g'(y_j),y_j)$ for $(f',g')$, gives
\[
 \|H_t-A^{(p)}\|_\infty\le t,\qquad\|H_t-B^{(p)}\|_\infty\le L-t,
\]
because $gg'(y_j)=\psi^{(p)}(y_j)$ and $f'f(x_i)=\varphi^{(p)}(x_i)$. Therefore $H_t\ge\max\{A^{(p)}-t,B^{(p)}-L+t\}$ entrywise. The diagonal of $H_t$ consists of the heights $a_i+t$ of $f(x_i)$ and $b_j+L-t$ of $g'(y_j)$, which is the diagonal~\eqref{eq:diag} of the max path. Since the matrix $C^{(p)}(t)=\max\{A^{(p)}-t,B^{(p)}-L+t\}$ is cophenetic (Lemma~\ref{lem:operations}), has the same diagonal as $H_t$ and satisfies $C^{(p)}(t)\le H_t$, Lemma~\ref{lem:antichain} shows that $\cT(C^{(p)}(t))$ has at most $k$ leaves at every grid time $t=t_\nu$.

\emph{Step 3: one pair of maps on a dense set.} Choose leaf maps $(\sigma_p,\tau_p)$ of $(\varphi^{(p)},\psi^{(p)})$. By Lemma~\ref{lem:E}, $E(\sigma_p,\tau_p)\le L$ and $(\varphi^{(p)},\psi^{(p)})$ is the $L$-interleaving defined by these maps, so $A^{(p)}=A^{\sigma_p,\tau_p,L}$, $B^{(p)}=B^{\sigma_p,\tau_p,L}$ and $C^{(p)}=C^{\sigma_p,\tau_p,L}$. There are finitely many pairs, so one pair $(\sigma,\tau)$ occurs for infinitely many $p$. For fixed $L$ the matrices $A,B$, hence the max path, are determined by $(\sigma,\tau)$, not by the chosen subdivisions or the particular representatives of the intermediate trees. Thus the max path for the repeated pair is the same on every grid of the infinite subsequence. To justify density, for any $t\in[0,L]$ choose for each such $p$ an integer $0\le\nu_p\le p$ with $|t-\nu_p L/p|\le L/p$. The integers $p$ in an infinite subset of the positive integers are unbounded, so these distances tend to zero. The max path has at most $k$ leaves at all the chosen grid points.

\emph{Step 4: every time.} Suppose that at some $t^*$ the max path had more than $k$ leaves. By Lemma~\ref{lem:antichain} there would be $k+1$ labels satisfying the finitely many strict inequalities~\eqref{eq:incomparable} at $t^*$. All entries are continuous in $t$, so the same inequalities hold on a neighbourhood of $t^*$ in $[0,L]$, which contains a grid point of the dense set; this contradicts Step~3.
\end{proof}

\section{The exact intrinsic distance at every leaf capacity}\label{sec:formula}

The normal form reduces the computation of $d_k$ to deciding, for fixed maps and a fixed $L$, whether the max path keeps at most $k$ leaves. That decision is a finite system of explicit linear inequalities.

\subsection{Expanded entries and incomparability witnesses}\label{ssec:witness}
Along the max path each entry is a maximum of four explicit quantities, which makes incomparability a finite system of linear inequalities in $t$ and $L-t$. Fix $\sigma,\tau$ and $L\ge E(\sigma,\tau)$, and write $\bar t=L-t$, so $t,\bar t\ge0$ and $t+\bar t=L$. For a label $u\in\bL_{n,m}$ put
\[
 \iota_M(i)=i,\quad \iota_N(i)=\sigma(i),\quad \theta_i=a_i+t;\qquad \iota_M(\bar j)=\tau(j),\quad \iota_N(\bar j)=j,\quad \theta_{\bar j}=b_j+\bar t.
\]
Expanding~\eqref{eq:AB} gives, for all labels $u,v$,
\begin{equation}\label{eq:expanded}
 C_{uv}(t)=\max\bigl\{\theta_u,\ \theta_v,\ M_{\iota_M(u)\iota_M(v)}-t,\ N_{\iota_N(u)\iota_N(v)}-\bar t\bigr\}.
\end{equation}
For two source labels, $B_{ii'}-L+t=\max\{N_{\sigma(i)\sigma(i')}-\bar t,\ a_i+t,\ a_{i'}+t\}$ and $A_{ii'}-t=M_{ii'}-t$, which dominates $a_i-t$ and $a_{i'}-t$; for two target labels the computation is symmetric; for a mixed pair, $A_{i\bar j}-t=\max\{M_{i\tau(j)}-t,\ b_j+\bar t\}$ and $B_{i\bar j}-L+t=\max\{N_{\sigma(i)j}-\bar t,\ a_i+t\}$. By Lemma~\ref{lem:antichain}, two distinct labels $u,v$ are incomparable at time $t$ if and only if one of the following \emph{witnesses} holds:
\[
 \text{($M$-witness)}\ \ M_{\iota_M(u)\iota_M(v)}-t>\max\{\theta_u,\theta_v\};\qquad \text{($N$-witness)}\ \ N_{\iota_N(u)\iota_N(v)}-\bar t>\max\{\theta_u,\theta_v\}.
\]
Each witness $w\in\{M,N\}$ for a pair $\{u,v\}$ is equivalent to three strict upper bounds
\begin{equation}\label{eq:witnessbounds}
 t<\alpha^w_{uv},\qquad \bar t<\beta^w_{uv},\qquad L<\kappa^w_{uv},
\end{equation}
where a missing bound is $+\infty$. With $a^{\max}_{ii'}=\max\{a_i,a_{i'}\}$ and $b^{\max}_{jj'}=\max\{b_j,b_{j'}\}$, the bounds are listed in Table~\ref{tab:witness}.

\begin{table}[ht]
\centering
\caption{Bounds of the witnesses. Each row is obtained by substituting $\theta_i=a_i+t$, $\theta_{\bar j}=b_j+\bar t$ and $t+\bar t=L$ into the two strict inequalities of the witness.}\label{tab:witness}
\small
\setlength{\tabcolsep}{4pt}\renewcommand{\arraystretch}{1.25}
\begin{tabular}{cccccc}
\toprule
pair & $w$ & inequalities & $\alpha^w$ & $\beta^w$ & $\kappa^w$\\
\midrule
$i,i'$ & $M$ & $M_{ii'}>a^{\max}_{ii'}+2t$ & $(M_{ii'}-a^{\max}_{ii'})/2$ & $\infty$ & $\infty$\\
$i,i'$ & $N$ & $N_{\sigma(i)\sigma(i')}>a^{\max}_{ii'}+L$ & $\infty$ & $\infty$ & $N_{\sigma(i)\sigma(i')}-a^{\max}_{ii'}$\\
$\bar j,\bar j'$ & $M$ & $M_{\tau(j)\tau(j')}>b^{\max}_{jj'}+L$ & $\infty$ & $\infty$ & $M_{\tau(j)\tau(j')}-b^{\max}_{jj'}$\\
$\bar j,\bar j'$ & $N$ & $N_{jj'}>b^{\max}_{jj'}+2\bar t$ & $\infty$ & $(N_{jj'}-b^{\max}_{jj'})/2$ & $\infty$\\
$i,\bar j$ & $M$ & $M_{i\tau(j)}>a_i+2t,\ M_{i\tau(j)}>b_j+L$ & $(M_{i\tau(j)}-a_i)/2$ & $\infty$ & $M_{i\tau(j)}-b_j$\\
$i,\bar j$ & $N$ & $N_{\sigma(i)j}>b_j+2\bar t,\ N_{\sigma(i)j}>a_i+L$ & $\infty$ & $(N_{\sigma(i)j}-b_j)/2$ & $N_{\sigma(i)j}-a_i$\\
\bottomrule
\end{tabular}
\end{table}

Equality in any of these strict comparisons makes that particular witness fail. It need not make the other witness fail. By~\eqref{eq:expanded}, the labels are comparable exactly when \emph{both} witness types fail, since then $C_{uv}=\max\{\theta_u,\theta_v\}$. Only in this latter situation is the pair excluded from an antichain. Thus capacity is tested by strict inequalities, also at the times where an entry of $C(t)$ changes from one affine expression to the other and at the boundary times $t=0$ and $t=L$.

\subsection{The threshold for fixed maps}\label{ssec:threshold}
For fixed maps, the leaf bound along the whole max path holds exactly when $L$ is at least an explicit threshold. Fix $k\ge\max(n,m)$. For a set $Q\subseteq\bL_{n,m}$ with $|Q|=k+1$, let $\binom Q2$ denote the set of its two-element subsets and let $w:\binom Q2\to\{M,N\}$ be a witness assignment. Write $w(u,v)=w(\{u,v\})$. For such $(Q,w)$, put
\[
 \alpha(Q,w)=\min_{\{u,v\}\in\binom Q2}\alpha^{w(u,v)}_{uv},\quad \beta(Q,w)=\min_{\{u,v\}\in\binom Q2}\beta^{w(u,v)}_{uv},\quad \kappa(Q,w)=\min_{\{u,v\}\in\binom Q2}\kappa^{w(u,v)}_{uv},
\]
\[
 \lambda(Q,w)=\begin{cases}0,&\min\{\alpha(Q,w),\beta(Q,w),\kappa(Q,w)\}\le0,\\ \min\{\kappa(Q,w),\ \alpha(Q,w)+\beta(Q,w)\},&\text{otherwise,}\end{cases}
\]
and
\begin{equation}\label{eq:Lambda}
 \Lambda_k(\sigma,\tau)=\max\Bigl\{E(\sigma,\tau),\ \max_{|Q|=k+1,\ w}\lambda(Q,w)\Bigr\},
\end{equation}
where the inner maximum is $0$ if $n+m\le k$. Every $\lambda(Q,w)$ is finite: since $|Q|=k+1>\max(n,m)$, $Q$ contains a mixed pair $\{i,\bar j\}$, and both witnesses of a mixed pair have finite $\kappa$.

\begin{lemma}[Exact capacity threshold]\label{lem:threshold}
For $L\ge E(\sigma,\tau)$, the max path $C^{\sigma,\tau,L}$ has at most $k$ leaves at every time if and only if $L\ge\Lambda_k(\sigma,\tau)$.
\end{lemma}

\begin{proof}
By Lemma~\ref{lem:antichain} the capacity fails at $t$ if and only if some $Q$ with $|Q|=k+1$ is pairwise incomparable at $t$, that is, if and only if for some choice $w$ all the inequalities~\eqref{eq:witnessbounds} hold for the pairs of $Q$. For fixed $(Q,w)$ these inequalities say $t<\alpha(Q,w)$, $\bar t<\beta(Q,w)$ and $L<\kappa(Q,w)$, with $t,\bar t\ge0$ and $t+\bar t=L$. If one of the three bounds is $\le0$, no $t$ satisfies them. Otherwise, for positive (possibly infinite) bounds $\alpha,\beta$, nonnegative $t,\bar t$ with $t+\bar t=L$, $t<\alpha$ and $\bar t<\beta$ exist if and only if $L<\alpha+\beta$: necessity follows by adding; for sufficiency with both bounds finite take $t=L\alpha/(\alpha+\beta)$, and if $\alpha=\infty$ (respectively $\beta=\infty$) take $t=L$ (respectively $t=0$). Including $L<\kappa(Q,w)$, the system is solvable if and only if $L<\lambda(Q,w)$. The capacity therefore fails for some $t$ if and only if $L<\lambda(Q,w)$ for some $(Q,w)$, and together with $L\ge E(\sigma,\tau)$ the negation is $L\ge\Lambda_k(\sigma,\tau)$.
\end{proof}

\section{Arithmetic candidates, exact values and an algorithm}\label{sec:algorithm}

The thresholds in~\eqref{eq:Lambda} are built from finitely many differences of matrix entries. Consequently every value of $d_k$ lies in an explicit finite set, and the threshold of Lemma~\ref{lem:threshold} can be located by a finite search.

\subsection{Candidate values}\label{ssec:candidates}
For the unrestricted distance $d_I$, a quadratic set of height-difference candidates is known~\cite[Lemma~5.1]{AFNSW18}; see also \cite[Lemma~8]{TW22}. The set~\eqref{eq:candidates} additionally includes sums of half-differences from the two endpoint trees to account for the capacity constraint. The possible values depend only on the matrices $M$ and $N$. Put
\[
 P_M=\Bigl\{\tfrac12(M_{ii'}-M_{ii}):i,i'\in[n]\Bigr\},\qquad P_N=\Bigl\{\tfrac12(N_{jj'}-N_{jj}):j,j'\in[m]\Bigr\},
\]
both containing $0$, and
\begin{equation}\label{eq:candidates}
 \cD(M,N)=\{|M_{ii'}-N_{jj'}|:i,i'\in[n],\ j,j'\in[m]\}\cup(P_M+P_N),
\end{equation}
where $P_M+P_N$ denotes the set of all sums of an element of $P_M$ and an element of $P_N$. The set $\cD(M,N)$ has at most $2n^2m^2$ elements, because there are at most $n^2m^2$ differences and at most $n^2m^2$ sums.

\begin{lemma}[Candidate values]\label{lem:candidates}
Every $\Lambda_k(\sigma,\tau)$ belongs to $\cD(M,N)$. If all differences between critical heights in the combined list of the two trees are integers, in particular if all leaf and branching heights are integers, then $\cD(M,N)\subseteq\frac12\Z_{\ge0}$.
\end{lemma}

\begin{proof}
A positive directional term of $E$ is a difference of an entry of $N$ and an entry of $M$, and a composition term lies in $P_M$ or $P_N\subseteq P_M+P_N$. By Table~\ref{tab:witness}, a finite $\alpha$-bound lies in $P_M$ (for a pair of source labels, $(M_{ii'}-a^{\max}_{ii'})/2$ is one of $(M_{ii'}-a_i)/2$, $(M_{ii'}-a_{i'})/2$), a finite $\beta$-bound lies in $P_N$, and a finite $\kappa$-bound is a difference of an entry of one matrix and a diagonal entry of the other. Minima select one of their arguments, so $\lambda(Q,w)$ is $0$, a finite $\kappa$-bound, or a sum in $P_M+P_N$; maxima and the final minimum also select arguments. For the integrality statement, every entry of a leaf matrix is a critical height (a diagonal is a birth, an off-diagonal is a branching height). Every entry difference $M_{ii'}-N_{jj'}$, $M_{ii'}-M_{ii}$ or $N_{jj'}-N_{jj}$ is a difference of heights, hence an integer, so every element of $\cD(M,N)$ lies in $\frac12\Z$, and it is nonnegative by definition.
\end{proof}

\subsection{Exact values and geodesics}\label{ssec:proofA}
The normal form, the threshold lemma and the candidate values combine into the exact formula.

\begin{proof}[Proof of Theorem~\ref{thm:formula}]
\emph{Normal form.} Let $\gamma$ be a rectifiable path of length $L$ from $T$ to $S$ inside $\MT_k$. Proposition~\ref{thm:normal} gives maps $\sigma,\tau$ with $E(\sigma,\tau)\le L$ whose max path $C(t)=\max\{A-t,B-L+t\}$, $0\le t\le L$, stays in $\MT_k$, and by Lemma~\ref{lem:maxpath} it joins $T$ to $S$ and has length at most $L$.

\emph{Exact formula.} Fix $k\ge\max(n,m)$. For any maps $\sigma,\tau$ and $L=\Lambda_k(\sigma,\tau)$, Lemmas~\ref{lem:maxpath} and~\ref{lem:threshold} give a path in $\MT_k$ of length at most $L$, so $d_k(T,S)\le\min_{\sigma,\tau}\Lambda_k(\sigma,\tau)$. Conversely, a rectifiable path in $\MT_k$ of length $L$ yields, by the normal form, maps $\sigma,\tau$ with $E(\sigma,\tau)\le L$ whose max path stays in $\MT_k$, and Lemma~\ref{lem:threshold} gives $\Lambda_k(\sigma,\tau)\le L$; paths of infinite length do not affect the infimum. Hence $d_k(T,S)=\min_{\sigma,\tau}\Lambda_k(\sigma,\tau)$. Each $\Lambda_k(\sigma,\tau)$ is finite, because every $\lambda(Q,w)$ is finite, and there are $m^nn^m$ pairs, so the minimum is attained. For a minimizing pair, the max path with $L=d_k(T,S)$ lies in $\MT_k$ and has length at most $d_k(T,S)$, hence exactly $d_k(T,S)$.

\emph{Geodesics.} The formula shows that $d_k$ is finite on $\MT_k$; it is symmetric, satisfies the triangle inequality by concatenation of paths, and separates points because $d_k\ge d_I$. Let $\gamma$ be the optimal max path on $[0,L]$, $L=d_k(T,S)$, and let $0\le t\le t'\le L$. The subarc on $[t,t']$ lies in $\MT_k$ and has $d_I$-length at most $t'-t$ by Lemma~\ref{lem:maxpath}, so $d_k(\gamma(t),\gamma(t'))\le t'-t$; the same bound for the initial and final subarcs and the triangle inequality give $L\le t+d_k(\gamma(t),\gamma(t'))+(L-t')$. Hence $d_k(\gamma(t),\gamma(t'))=t'-t$, and $\gamma$ is a geodesic for $d_k$.

\emph{Candidate values.} By Lemma~\ref{lem:candidates}, $d_k(T,S)$ belongs to $\cD(M,N)$, a set determined by $M$ and $N$ with at most $2n^2m^2$ elements. For integer leaf and branching heights Lemma~\ref{lem:candidates} gives $d_k(T,S)\in\frac12\Z$.
\end{proof}

\subsection{The algorithm}\label{ssec:algo}
The proof of Theorem~\ref{thm:formula} is constructive. Along a max path, the entry $C_{uv}(t)=\max\{A_{uv}-t,\ B_{uv}-L+t\}$ changes from one affine expression to the other only at the \emph{knot}
\begin{equation}\label{eq:knots}
 t_{uv}=\tfrac12\bigl(A_{uv}-B_{uv}+L\bigr)\in[0,L],
\end{equation}
which is rational for rational heights and rational $L$. The witness formula~\eqref{eq:Lambda} is finite but has $2^{\binom{k+1}2}$ witness choices for each $Q$; the following procedure avoids that enumeration. (i) Form and sort $\cD(M,N)$. (ii) For each of the $m^nn^m$ pairs $(\sigma,\tau)$ compute $E(\sigma,\tau)$. (iii) For a candidate $L\ge E(\sigma,\tau)$, form $A,B$ and evaluate the leaf count of $C(t)$ at $t=0$, $t=L$, every knot~\eqref{eq:knots} and one interior point of each interval between consecutive knots. (iv) By Lemma~\ref{lem:threshold} feasibility is monotone in $L$, because the bounds in Table~\ref{tab:witness} do not depend on $L$; binary search over $\cD(M,N)$ returns $\Lambda_k(\sigma,\tau)$, and minimizing over pairs returns $d_k$.

Step (iii) is exact: between consecutive knots every entry of $C(t)$ is affine, so each difference $C_{uv}-C_{uu}$ is affine and nonnegative there, hence identically zero or positive on the whole open interval; all comparability relations, and therefore the leaf count, are constant between knots. The leaf count of a matrix $H$ is computed without searching antichains: delete every label $u$ having a label $v$ with $H_{uv}=H_{uu}$ and $H_{vv}<H_{uu}$, and among labels with $H_{uv}=H_{uu}=H_{vv}$ keep one representative; the remaining labels are exactly the leaves. The largest element of $\cD(M,N)$ is always feasible, since it is at least $E$ and every finite $\kappa$-bound, and every $Q$ of size $k+1$ contains a mixed pair. There are at most $(n+m)(n+m+1)/2$ distinct entry knots before removing repetitions. Forming and sorting this list costs $O((n+m)^2\log(n+m))$ operations. At each of at most $(n+m)(n+m+1)+3$ knots and interval samples, computing all entries and comparing all pairs costs $O((n+m)^2)$. The total arithmetic cost of one capacity test is therefore $O((n+m)^4)$ (apart from bit costs); the enumeration of maps is exponential, and no polynomial bound is claimed.

\begin{remark}[Least capacity for a prescribed length]\label{rem:profile}
Theorem~\ref{thm:formula} answers the dual question as well. For $L\ge d_I(T,S)$, the least capacity $k$ admitting a path from $T$ to $S$ of length at most $L$ is
\[
 \min_{E(\sigma,\tau)\le L}\ \max_{0\le t\le L}\#\Lv\bigl(\cT(C^{\sigma,\tau,L}(t))\bigr),
\]
and the inner maximum is computed by step (iii). Indeed, a max path supplies a path of the displayed capacity. Conversely, if a path of length $L'\le L$ lies in $\MT_k$, Proposition~\ref{thm:normal} gives maps with $E(\sigma,\tau)\le L'$ whose max path at parameter $L'$ stays in $\MT_k$, so $\Lambda_k(\sigma,\tau)\le L'\le L$ by Lemma~\ref{lem:threshold}, and the same lemma shows that the max path at parameter $L$ also stays in $\MT_k$. The inner maximum is at least $\max(n,m)$, because the path starts at $T$ and ends at $S$.
\end{remark}

\begin{remark}[Heights of optimal paths]\label{rem:clip}
Optimal paths may be chosen with all leaf and branch heights inside $[h_-,h_+]$, the range of leaf and branch heights of $T$ and $S$. Indeed, for $q(c)=\min\{h_+,\max\{h_-,c\}\}$ the entrywise image $q(C(t))$ is cophenetic by Lemma~\ref{lem:operations}. Every entry of $A$ and of $B$ is at least $h_-$, so $q$ acts on these entries as $c\mapsto\min\{h_+,c\}$. Every leaf and every branch point of $T$ has height at most $h_+$, so $T$ has exactly one point at each height $t\ge h_+$, and that point is an ancestor of every point of smaller height. Replace each paired point of $T$ above height $h_+$ by the point of $T$ of height $h_+$, and keep the other paired points. This changes every cophenetic entry $c$ into $\min\{h_+,c\}$: the least common ancestor of two points of height at most $h_+$ has height at most $h_+$, and the least common ancestor of a point of height at least $h_+$ with any point of $T$ is the higher of the two. So $q(A)$ is the cophenetic matrix of the new points, which still include all leaves of $T$; hence $\cT(q(A))=T$, and likewise $\cT(q(B))=S$, so the path $t\mapsto\cT(q(C(t)))$ joins $T$ to $S$. Moreover $q(C(t))$ satisfies $\|q(C(t))-q(C(t'))\|_\infty\le|t-t'|$ because $q$ is $1$-Lipschitz, and has no more leaves than $C(t)$: since $q$ is nondecreasing, a strict inequality $q(c)>\max\{q(c'),q(c'')\}$ implies $c>\max\{c',c''\}$, so antichains for $q(C(t))$ are antichains for $C(t)$ (Lemma~\ref{lem:antichain}). In particular, if the original path has optimal length for a given capacity, the clipped path has length no greater, stays within that capacity, and must have the same optimal length by the defining infimum.
\end{remark}

\section{Anchored interleavings and the universal leaf bound}\label{sec:anchor}

A source label $i$ and a target label $\bar j$ form a \emph{mutual pair} for leaf maps $\sigma,\tau$ if $\sigma(i)=j$ and $\tau(j)=i$. The two labels of a mutual pair stay comparable along the whole max path, so they never contribute two leaves. Mutual pairs are created by a surgery on one map of an interleaving that keeps its parameter.

\subsection{The anchoring surgery}\label{ssec:surgery}
The choice of a preimage and extension along a monotone segment is related to the construction of the reverse map in \cite[Lemma~2, Case~2]{TW22}. Disjoint mutual leaf pairs can be imposed on an existing interleaving by retaining one map and modifying the other only below minimal image points. The modification sends each descendant of a minimal image point to the ray of a chosen preimage leaf. For an $L$-interleaving $(\varphi,\psi)$ between $T$ and $S$, the image $\varphi(T)$ is upward closed in $S$, because $\varphi(u[t])=\varphi(u)[t+L]$ for $t\ge h(u)$ (Lemma~\ref{lem:compose}); it is the union of the upward paths of the finitely many points $\varphi(x_i)$, and its minimal points are among these. As in Section~\ref{ssec:main}, $\omega(\varphi)\ge1$ denotes the number of minimal points of $\varphi(T)$ and $\omega(\psi)\ge1$ that of $\psi(S)$.

\begin{lemma}[Anchoring]\label{lem:anchor}
Let $(\varphi,\psi)$ be an $L$-interleaving between $T$ and $S$, $L\ge0$, and let $z_1,\dots,z_\omega$, $\omega=\omega(\varphi)$, be the minimal points of $\varphi(T)$. For each $\nu\in[\omega]$ choose a leaf $x^{(\nu)}$ of $T$ with $\varphi(x^{(\nu)})=z_\nu$. Put $Z_\nu=\{v\in S:v\preceq z_\nu\}$ and
\[
 \psi'(v)=\begin{cases}x^{(\nu)}\bigl[h(v)+L\bigr],&v\in Z_\nu,\\ \psi(v),&v\notin Z_1\cup\dots\cup Z_\omega.\end{cases}
\]
Then $(\varphi,\psi')$ is an $L$-interleaving. Moreover, choose a leaf $y^{(\nu)}\preceq z_\nu$ for each $\nu$ and write $x^{(\nu)}=x_{i_\nu}$, $y^{(\nu)}=y_{j_\nu}$. Then $(\varphi,\psi')$ has leaf maps $\sigma,\tau$ with $\sigma(i_\nu)=j_\nu$ and $\tau(j_\nu)=i_\nu$ for every $\nu$, and the $\omega$ mutual pairs $(i_\nu,\bar j_\nu)$ are pairwise disjoint.
\end{lemma}

\begin{proof}
\emph{Preimage leaves exist.} If $z_\nu=\varphi(u)$ and $x\preceq u$ is a leaf, then $\varphi(x)\preceq z_\nu$ and $\varphi(x)\in\varphi(T)$, so $\varphi(x)=z_\nu$ by minimality.

\emph{The sets $Z_\nu$ are disjoint.} A point below $z_\nu$ and $z_{\nu'}$ would make $z_\nu,z_{\nu'}$ comparable, which is impossible for distinct minimal points.

\emph{The new map is defined.} For $v\in Z_\nu$, the point $\varphi\psi(v)=v^{2L}$ lies in $\varphi(T)$ and on the upward path of $v$, as does $z_\nu$; the two are comparable, and $v^{2L}\prec z_\nu$ would contradict minimality. Hence $h(z_\nu)\le h(v)+2L$, that is $h(v)+L\ge h(z_\nu)-L=h(x^{(\nu)})$, so $x^{(\nu)}[h(v)+L]$ exists.

\emph{Agreement and continuity.} Each $Z_\nu$ is closed in $S$: it is the union of the finitely many closed segments that join a leaf below $z_\nu$ to $z_\nu$. At $z_\nu$ the two definitions agree: $\psi(z_\nu)=\psi\varphi(x^{(\nu)})=x^{(\nu)}[h(x^{(\nu)})+2L]=x^{(\nu)}[h(z_\nu)+L]$. The set $Z_\nu\setminus\{z_\nu\}$ is open in $S$: the points near a point $v\prec z_\nu$ are either below $v$ or slightly above $v$ on its upward path, and all of them are below $z_\nu$. So $Z_\nu$ meets the closure of its complement only at $z_\nu$. On $Z_\nu$ the map $\psi'$ is the height function followed by the height parametrization of the ray of $x^{(\nu)}$, which is continuous. The closed set $S\setminus\bigcup_\nu(Z_\nu\setminus\{z_\nu\})$ is assigned the original map $\psi$; it and the finitely many closed sets $Z_\nu$ cover $S$, and the assignments agree on their intersections $\{z_\nu\}$. The finite closed-set pasting lemma therefore gives continuity of $\psi'$, and both assignments raise heights by $L$.

\emph{Ancestry.} Let $v\preceq v'$. If both lie in $Z_\nu$, then $\psi'(v)\preceq\psi'(v')$ on the ray of $x^{(\nu)}$. If $v\in Z_\nu$ and $v'\notin Z_\nu$, then $z_\nu\preceq v'$; moreover $v'\notin Z_{\nu'}$ for $\nu'\ne\nu$, since otherwise $z_\nu\preceq v'\preceq z_{\nu'}$. Hence $\psi'(v)\preceq\psi'(z_\nu)=\psi(z_\nu)\preceq\psi(v')=\psi'(v')$. If $v\notin\bigcup Z_\nu$ then $v'\notin\bigcup Z_\nu$, since $v\preceq v'\preceq z_\nu$ would put $v$ in $Z_\nu$.

\emph{Compositions.} For $v\in Z_\nu$, $\varphi\psi'(v)=\varphi(x^{(\nu)})[h(v)+2L]=z_\nu[h(v)+2L]=v^{2L}$, using $h(v)+2L\ge h(z_\nu)$ and $v\preceq z_\nu$; outside the sets $Z_\nu$ nothing changed. If $\varphi(u)\in Z_\nu$, then $\varphi(u)\in\varphi(T)$ is below $z_\nu$, so $\varphi(u)=z_\nu$ and $\psi'\varphi(u)=\psi(z_\nu)=\psi\varphi(u)=u^{2L}$; otherwise $\psi'\varphi(u)=\psi\varphi(u)$.

\emph{Mutual pairs.} Distinct $\nu$ give distinct $x^{(\nu)}$, because their images differ, and distinct $y^{(\nu)}$, because the sets $Z_\nu$ are disjoint. Since $y^{(\nu)}\preceq z_\nu=\varphi(x^{(\nu)})$, the value $\sigma(i_\nu)=j_\nu$ is admissible for a leaf map, and since $\psi'(y^{(\nu)})$ lies on the ray of $x^{(\nu)}$, so is $\tau(j_\nu)=i_\nu$; the remaining values of $\sigma$ and $\tau$ are chosen among the admissible ones.
\end{proof}

\begin{remark}[Matrix form for a lowest leaf]\label{rem:anchormatrix}
If $x_{i_0}$ is a leaf of globally minimal height, then $z=\varphi(x_{i_0})$ is a minimal point of $\varphi(T)$, because every point of $\varphi(T)$ has height at least $a_{i_0}+L=h(z)$. The proof of Lemma~\ref{lem:anchor} applies verbatim when the surgery is performed below any subset of the minimal points, in particular below $z$ alone. In terms of leaf maps, the surgery at $z$ keeps $\sigma$ and replaces $\tau$ by $\tau'(j)=i_0$ when $N_{j\sigma(i_0)}\le a_{i_0}+L$ (which says $y_j\preceq z$) and $\tau'(j)=\tau(j)$ otherwise; then $\tau'\sigma(i_0)=i_0$ and $E(\sigma,\tau')\le L$.
\end{remark}

\begin{corollary}[Anchored formula for $d_I$]\label{cor:anchored}
If $x_{i_0}$ is a leaf of globally minimal height, then $d_I(T,S)=\min\{E(\sigma,\tau):\tau(\sigma(i_0))=i_0\}$, a minimum over $m^nn^{m-1}$ pairs.
\end{corollary}

\begin{proof}
The restricted minimum is at least $d_I$. Conversely, apply Remark~\ref{rem:anchormatrix} to an attaining pair at $L=d_I(T,S)$. The count holds because for each $\sigma$ the value $\tau(\sigma(i_0))$ is prescribed.
\end{proof}

For the geodesic bound the surgery is applied at parameter $d_I(T,S)$ (the lemma itself works for every $L$-interleaving). It is not known whether it preserves a capacity smaller than $n+m-1$, so the formula of Theorem~\ref{thm:formula} keeps all $m^nn^m$ pairs.

\subsection{Mutual pairs and long bars}\label{ssec:nm1}
Mutual pairs bound antichains of the max path, and long bars force many minimal points in the image of an interleaving map; together with the anchoring surgery these two facts give geodesics with at most $n+m-1$ leaves.

\begin{lemma}[Mutual pairs]\label{lem:mutual}
Let $L\ge E(\sigma,\tau)$ and suppose that $\sigma,\tau$ have $\omega$ pairwise disjoint mutual pairs $(i_\nu,\bar j_\nu)$, $\nu\in[\omega]$. Then the max path $C^{\sigma,\tau,L}$ has at most $n+m-\omega$ leaves at every time.
\end{lemma}

\begin{proof}
By~\eqref{eq:expanded}, with $t,\bar t\ge0$, and because $\tau(j_\nu)=i_\nu$ and $\sigma(i_\nu)=j_\nu$ turn the last two terms into diagonal entries,
\[
 C_{i_\nu\bar j_\nu}(t)=\max\{a_{i_\nu}+t,\ b_{j_\nu}+\bar t,\ M_{i_{\nu}i_\nu}-t,\ N_{j_{\nu}j_\nu}-\bar t\}=\max\{\theta_{i_\nu},\theta_{\bar j_\nu}\},
\]
since $M_{i_{\nu}i_\nu}-t=a_{i_\nu}-t\le a_{i_\nu}+t$ and $N_{j_{\nu}j_\nu}-\bar t=b_{j_\nu}-\bar t\le b_{j_\nu}+\bar t$. So $i_\nu$ and $\bar j_\nu$ are comparable at every time, and an antichain of $C(t)$ contains at most one label of each of the $\omega$ disjoint pairs, hence at most $n+m-\omega$ labels. Lemma~\ref{lem:antichain} turns this into the bound on leaves.
\end{proof}

\begin{lemma}[Long bars give minimal points]\label{lem:longbars}
Let $(\varphi,\psi)$ be an $\varepsilon$-interleaving between $T$ and $S$. Then $\omega(\varphi)$ is at least the number of bars of $\Bars(S)$, the essential bar included, of length greater than $2\varepsilon$.
\end{lemma}

\begin{proof}
Use the total elder order of Section~\ref{ssec:barcodes}; include the globally eldest leaf corresponding to the essential bar. A leaf $y$ of birth $h(y)$ whose bar has length greater than $2\varepsilon$ is the elder representative of its component at height $h(y)+2\varepsilon$: otherwise that component would already contain an earlier leaf and the bar would have ended no later than this height. Put $z_y=y^{2\varepsilon}=\varphi\psi(y)\in\varphi(T)$. Because $\varphi(T)$ is the union of finitely many upward rays starting at images of source leaves, there is at least one minimal point of $\varphi(T)$ below $z_y$.

The points $z_y$ for distinct long bars are incomparable. Suppose otherwise, say $z_y\preceq z_{y'}$. Then $h(y)+2\varepsilon\le h(y')+2\varepsilon$, hence $h(y)\le h(y')$, and $y$ belongs to the component represented by $z_{y'}$. If $h(y)<h(y')$, this contradicts the fact that $y'$ is its elder representative. If $h(y)=h(y')$, the two comparable points have the same height and must coincide. The earlier of $y,y'$ in the tie-breaking order is then present in the component of the later one at height $h(y)+2\varepsilon$, contradicting survival of the later bar. This proves incomparability, including the essential bar. If a single minimal image point lay below two of the $z_y$, those two would be ancestors of that point and hence comparable. Consequently choosing one minimal image point below each $z_y$ gives an injection of the long bars into the set of minimal points of $\varphi(T)$, as required.
\end{proof}

\begin{proposition}[Geodesics with few leaves]\label{prop:geodesic}
Let $\delta=d_I(T,S)$ and let $(\varphi,\psi)$ be an optimal interleaving. There is a $d_I$-geodesic from $T$ to $S$, given by a max path, all of whose trees have at most $n+m-\max\{\omega(\varphi),\omega(\psi)\}$ leaves. In particular they have at most $n+m-1$ leaves, and at most $n+m-\xi$ leaves, where $\xi$ is the larger of the number of bars of $\Bars(T)$ and the number of bars of $\Bars(S)$, the essential bars included, longer than $2\delta$.
\end{proposition}

\begin{proof}
Lemma~\ref{lem:anchor}, applied below all minimal points of $\varphi(T)$, gives a $\delta$-interleaving $(\varphi,\psi')$ with leaf maps $\sigma,\tau$ that have $\omega(\varphi)$ pairwise disjoint mutual pairs, and $E(\sigma,\tau)\le\delta$ by Lemma~\ref{lem:E}. By Lemmas~\ref{lem:maxpath} and~\ref{lem:mutual}, the max path $\gamma(t)=\cT(C^{\sigma,\tau,\delta}(t))$, $0\le t\le\delta$, is a $1$-Lipschitz path from $T$ to $S$ with at most $n+m-\omega(\varphi)$ leaves at every time. It is a $d_I$-geodesic: for $t\le t'$ the triangle inequality gives $\delta\le t+d_I(\gamma(t),\gamma(t'))+(\delta-t')$, so $d_I(\gamma(t),\gamma(t'))\ge t'-t$, and the reverse inequality is the Lipschitz bound. The roles of the two trees can be exchanged. Lemma~\ref{lem:anchor}, applied to the $\delta$-interleaving $(\psi,\varphi)$ between $S$ and $T$, modifies $\varphi$ below the minimal points of $\psi(S)$ and gives a $\delta$-interleaving $(\varphi',\psi)$ between $T$ and $S$ with leaf maps $\sigma',\tau'$ and $\omega(\psi)$ pairwise disjoint pairs of leaves $x_i,y_j$ such that $\tau'(j)=i$ and $\sigma'(i)=j$. These are mutual pairs for $\sigma',\tau'$, the definition of a mutual pair being symmetric in the two trees, so the same argument shows that the max path $\cT(C^{\sigma',\tau',\delta}(t))$ is a $d_I$-geodesic from $T$ to $S$ with at most $n+m-\omega(\psi)$ leaves at every time. Of the two geodesics, take the one with fewer leaves. Since $\varphi(T)$ is nonempty, $\omega(\varphi)\ge1$. With $\xi_T$, $\xi_S$ and $\xi=\max\{\xi_T,\xi_S\}$ as in Section~\ref{ssec:main}, Lemma~\ref{lem:longbars} gives $\omega(\varphi)\ge\xi_S$ and, applied to $(\psi,\varphi)$, $\omega(\psi)\ge\xi_T$, so $\max\{\omega(\varphi),\omega(\psi)\}\ge\xi$.
\end{proof}

\section{Sharpness}\label{sec:sharp}

The capacity $n+m-1$ of Proposition~\ref{prop:geodesic} cannot be improved for any pair of leaf counts. For the combs of the sharp family, every path shorter than twice the interleaving distance must pass through a tree with $n+m-1$ leaves.

\subsection{The sharp family}\label{ssec:family}
The endpoints are canonical combs whose finite bars all have length $2\delta$. Fix $\delta>0$ and integers $n,m\ge1$, and put
\[
 a_0=b_0=0,\qquad a_i=\frac{i\delta}{4n}\ (1\le i<n),\qquad b_j=4\delta+\frac{j\delta}{4m}\ (1\le j<m).
\]
Let $T_n$ be the comb with essential bar $[0,\infty)$ and finite bars $[a_i,a_i+2\delta)$, and $S_m$ the comb with essential bar $[0,\infty)$ and finite bars $[b_j,b_j+2\delta)$; each finite branch is attached directly to the essential branch at its death. The leaves are indexed by $0,\dots,n-1$ and $0,\dots,m-1$, with $0$ the leaf of the essential bar; the other leaves, and their source and target labels, are called finite; for $n=m=1$ both trees are the tree $T_1=S_1$ with a single leaf at height $0$. For distinct indices the cophenetic entries are
\[
 M_{ii'}=\max\{a_i,a_{i'}\}+2\delta,\qquad N_{jj'}=\max\{b_j,b_{j'}\}+2\delta,
\]
including pairs that contain the index $0$. Every finite target birth exceeds every source birth by more than $2\delta$.

\begin{figure}[ht]
\centering
\includegraphics[width=\textwidth]{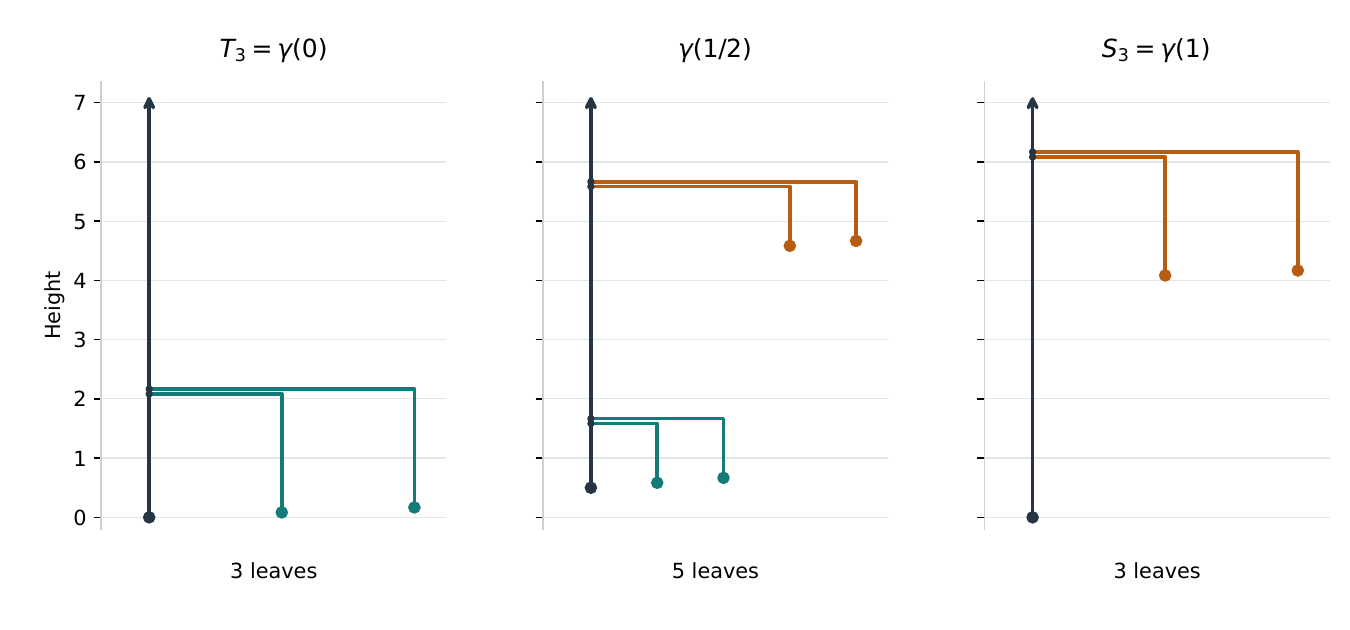}
\caption{The sharp family for $n=m=3$ and $\delta=1$, with $a_i=i/12$ and $b_j=4+j/12$. The panels show $T_3$, the midpoint of the max-path geodesic with both leaf maps constantly $0$, and $S_3$; their leaf counts are $3$, $5$ and $3$. Proposition~\ref{thm:sharp} gives $d_I=1$ and $d_3=d_4=2$.}\label{fig:sharp}
\end{figure}

\subsection{The capacity profile of the family}\label{ssec:sharpproof}
The lower bound is obtained by evaluating the normal form at the midpoint, where all source labels and all finite target labels are pairwise incomparable.

\begin{proposition}[Sharp capacity profile]\label{thm:sharp}
For $n,m\ge2$,
\[
 d_k(T_n,S_m)=\begin{cases}2\delta,&\max(n,m)\le k\le n+m-2,\\ \delta,&k\ge n+m-1,\end{cases}
\]
and $d_I(T_n,S_m)=\delta$; every $d_I$-geodesic between $T_n$ and $S_m$ passes through a tree with at least $n+m-1$ leaves. If exactly one of $n,m$ equals $1$, then $d_I=\delta$ and the other endpoint already has $n+m-1$ leaves.
\end{proposition}

\begin{proof}
\emph{Interleaving distance.} With $\sigma\equiv0$ and $\tau\equiv0$, all directional terms of~\eqref{eq:E} are at most $0$, because the essential births are $0$ and all entries are nonnegative, and the composition term for each finite source or target leaf equals $\delta$; the terms for the essential leaves are zero. At least one finite leaf exists, so $E=\delta$ and $d_I\le\delta$. Suppose an $L$-interleaving with $L<\delta$ existed. A source leaf sent to a finite target leaf $j$ would violate $b_j\le a_i+L$, so $\sigma\equiv0$. If $\tau(0)=i\ne0$, the composition condition at the source leaf $0$ would require $M_{0i}=a_i+2\delta\le2L$, which is false; so $\tau(0)=0$. If $n\ge2$, the composition condition at a finite source leaf $i$ requires $M_{i0}-a_i=2\delta\le2L$, false; if $n=1$ then $m\ge2$ and the condition at a finite target leaf requires $N_{j0}-b_j=2\delta\le2L$, false. Hence $d_I=\delta$.

\emph{Lower bound below capacity $n+m-1$.} Let $k\le n+m-2$ and suppose a rectifiable path inside $\MT_k$ has length $L<2\delta$. Then $L\ge d_I=\delta>0$. By Proposition~\ref{thm:normal} there are $\sigma,\tau$ with $E(\sigma,\tau)\le L$ whose max path stays in $\MT_k$, and as above $\sigma\equiv0$, because $b_j-a_i>2\delta>L$. At $t=L/2$ consider the $n+m-1$ labels formed by all source labels and all finite target labels; their diagonal entries are $a_i+L/2$ and $b_j+L/2$. For distinct source labels, $C_{ii'}(L/2)\ge M_{ii'}-L/2=\max\{a_i,a_{i'}\}+2\delta-L/2>\max\{a_i,a_{i'}\}+L/2$. For distinct finite target labels, $C_{\bar j\bar j'}(L/2)\ge N_{jj'}-L/2>\max\{b_j,b_{j'}\}+L/2$ in the same way. For a source label $i$ and a finite target label $\bar j$, since $\sigma(i)=0$,
\[
 C_{i\bar j}(L/2)\ge N_{0j}-L/2=b_j+2\delta-L/2,
\]
which exceeds $b_j+L/2$ because $L<2\delta$ and exceeds $a_i+L/2$ because $b_j-a_i>2\delta>L$. These labels are pairwise incomparable, so the max path has at least $n+m-1>k$ leaves at $t=L/2$, a contradiction. Hence $d_k\ge2\delta$.

\emph{Upper bound with capacity $\max(n,m)$.} In the labelled presentation of $T_n$, replace each finite bar by $[a_i+t,\,a_i+2\delta-t)$ for $0\le t\le\delta$, keeping the essential birth $0$. The resulting matrices are the cophenetic matrices of the combs with these bars; at $t=\delta$ every finite label becomes a point of the essential ray, so the matrix presents $T_1$. Finite diagonal entries move with slope $1$, off-diagonal entries with slope $-1$, and the essential diagonal is fixed, so Lemma~\ref{lem:labelled} gives a $1$-Lipschitz path from $T_n$ to $T_1$ with at most $n$ leaves. The same construction gives a path from $S_m$ to $S_1=T_1$ with at most $m$ leaves. Their concatenation, with the second reversed, has length at most $2\delta$ and capacity $\max(n,m)$. For $k\ge n+m-1$, Proposition~\ref{prop:geodesic} gives a path of length $d_I=\delta$ inside $\MT_{n+m-1}$; this proves the formula. A $d_I$-geodesic has length $\delta<2\delta$, so it must leave $\MT_{n+m-2}$.

If exactly one of $n,m$ is $1$, the argument for the interleaving distance above still gives $d_I=\delta$, and the endpoint with $n+m-1$ leaves forces that capacity.
\end{proof}

\subsection{Capacity of interleaving geodesics}\label{ssec:proofB}
Proposition~\ref{prop:geodesic} produces the geodesics, and the sharp family shows that their capacity cannot be lowered.

\begin{proof}[Proof of Theorem~\ref{thm:capacity}]
\emph{Existence.} Optimal interleavings exist by Lemma~\ref{lem:E}. For every optimal interleaving $(\varphi,\psi)$, Proposition~\ref{prop:geodesic} gives a $d_I$-geodesic from $T$ to $S$ inside $\MT_{n+m-\max\{\omega(\varphi),\omega(\psi)\}}$. Since $\max\{\omega(\varphi),\omega(\psi)\}\ge\xi\ge1$, this path lies in both $\MT_{n+m-\xi}$ and $\MT_{n+m-1}$. For $k\ge n+m-1$, which is at least $\max(n,m)$, this gives $d_I\le d_k\le d_I$.

\emph{Sharpness.} For $n,m\ge2$ and $\delta>0$, Proposition~\ref{thm:sharp} gives combs $T_n,S_m$ with the displayed capacity profile and $d_I(T_n,S_m)=\delta$, so the capacity $n+m-1$ cannot be lowered. If exactly one of $n,m$ equals $1$, one endpoint already has $n+m-1$ leaves, and for $n=m=1$ the capacity $1$ is necessary because $\MT_0$ is empty. Finally, for $k\ge2$ the pair $T_k,S_k$ satisfies $\max(k,k)=k\le2k-2$, so $d_k(T_k,S_k)=2\delta>\delta=d_I(T_k,S_k)$; thus $d_k>d_I$ occurs at every capacity $k\ge2$.
\end{proof}

If all bars of both trees are longer than $2d_I(T,S)$, Lemma~\ref{lem:longpendant} gives $n=m$ and $\xi=n$, so a geodesic exists inside $\MT_n$.

\section{The universal factor two}\label{sec:factor}

Theorem~\ref{thm:capacity} shows that a leaf constraint can double the distance. It can never do more: pruning a $d_I$-geodesic by the distance to its nearer endpoint gives a path of at most twice the length whose trees have no more leaves than that endpoint.

\subsection{Pruning}\label{ssec:pruning}
Trimming by a descendant-extent threshold appears in \cite[Lemma~5.6 and the subsequent remark]{AFNSW18}. Taking the upward-shift image and recentering its heights permits a threshold that varies along the path. For a finite merge tree $U$ and $\vartheta\ge0$, let $\Prn_\vartheta(U)$ be the subset $\shift_{2\vartheta}(U)=\{u^{2\vartheta}:u\in U\}$, which is upward closed, with the height function $h-\vartheta$. On the barcode, this pruning deletes finite bars of length at most $2\vartheta$ and moves both finite endpoints of the surviving bars inward by $\vartheta$; the essential birth increases by $\vartheta$.

\begin{lemma}[Matrix form of pruning]\label{lem:prunematrix}
If $H$ is the cophenetic matrix of a list of points of $U$ containing all its leaves, then $\Prn_\vartheta(U)=\cT(\Prn_\vartheta H)$, where
\[
 (\Prn_\vartheta H)_{uv}=\max\{H_{uv}-\vartheta,\ H_{uu}+\vartheta,\ H_{vv}+\vartheta\}.
\]
Consequently, for cophenetic $H,H'$ on the same labels and $\vartheta,\vartheta'\ge0$, $\|\Prn_\vartheta H-\Prn_{\vartheta'}H'\|_\infty\le\|H-H'\|_\infty+|\vartheta-\vartheta'|$. Moreover, if $\Bars(U)$ has essential bar $[s_0,\infty)$, then $\Bars(\Prn_\vartheta(U))$ consists of the essential bar $[s_0+\vartheta,\infty)$ and of the bars $[s+\vartheta,e-\vartheta)$ for the finite bars $[s,e)$ of $\Bars(U)$ with $e-s>2\vartheta$; in particular $\Prn_\vartheta(U)$ has as many leaves as $\Bars(U)$ has bars of length greater than $2\vartheta$, the essential bar included.
\end{lemma}

\begin{proof}
Every point of $\shift_{2\vartheta}(U)$ lies above $x^{2\vartheta}$ for a leaf $x$, and every leaf is a label, so $\shift_{2\vartheta}(U)$ is the union of the upward paths of the points $u^{2\vartheta}$, $u$ a label; in particular it is a finite merge tree (Section~\ref{ssec:mt}). The least common ancestor of $u^{2\vartheta}$ and $v^{2\vartheta}$ is the point of the common part of the upward paths of $u$ and $v$ at the least height that is at least $H_{uu}+2\vartheta$ and $H_{vv}+2\vartheta$, so its height is $\max\{H_{uv},H_{uu}+2\vartheta,H_{vv}+2\vartheta\}$, and subtracting $\vartheta$ gives the formula. The estimate holds because each entry is a maximum of three terms, each moving by at most $\|H-H'\|_\infty+|\vartheta-\vartheta'|$. For the leaf count, first retain the original height on $V=\shift_{2\vartheta}(U)$. A point $z$ at height $t$ belongs to $V$ exactly if it has a descendant of height $t-2\vartheta$. Thus $\mathbb V_t(V)$, the free vector space on the points of $V$ at height $t$ defined as in the proof of Theorem~\ref{thm:stability}, is exactly the image of the structure map $\mathbb V_{t-2\vartheta}(U)\to\mathbb V_t(U)$, viewed inside $\mathbb V_t(U)$. These identifications commute with the structure maps: shifting a point up in the source or shifting its image up in $V$ gives the same point. In the interval decomposition established in the proof of Theorem~\ref{thm:stability}, the image of a structure map is the direct sum of the images on its summands. A summand $[s,e)$ contributes its one-dimensional space precisely if $s\le t-2\vartheta\le t<e$, namely on $[s+2\vartheta,e)$; it is absent if $e-s\le2\vartheta$. The same calculation with $e=+\infty$ gives the shifted essential birth. Changing the height to $h-\vartheta$ subtracts $\vartheta$ from each surviving finite endpoint and from the essential birth. Therefore the module of the pruned tree is a direct sum of the interval modules of $[s_0+\vartheta,\infty)$ and of $[s+\vartheta,e-\vartheta)$ for the finite bars with $e-s>2\vartheta$. The proof of Theorem~\ref{thm:stability} shows that the same module is the direct sum of the interval modules of the bars of $\Bars(\Prn_\vartheta(U))$, and, by the Krull--Remak--Schmidt--Azumaya theorem, the intervals of such a decomposition are unique~\cite[Theorem~2.7]{CdSGO16}; hence these intervals are exactly the bars of the pruned tree. The number of its leaves equals the number of its bars, including the essential bar, by Section~\ref{ssec:barcodes}. This proves the assertion even at the threshold $e-s=2\vartheta$.
\end{proof}

\begin{lemma}[Pruning near a tree]\label{lem:pruneleaves}
If $d_I(U,T)\le\vartheta$, then $\#\Lv(\Prn_\vartheta(U))\le\#\Lv(T)$.
\end{lemma}

\begin{proof}
By Lemmas~\ref{lem:E} and~\ref{lem:compose} there is a $\vartheta$-interleaving $(\varphi,\psi)$ between $U$ and $T$. The leaves of $\Prn_\vartheta(U)$ are the minimal points of $\shift_{2\vartheta}(U)$. A minimal point $z$ of $\shift_{2\vartheta}(U)$ has the form $x^{2\vartheta}$ for a leaf $x$ of $U$: if $z=u^{2\vartheta}$ and $x\preceq u$ is a leaf, then $x^{2\vartheta}\preceq z$ lies in the set, so equality holds. For each minimal point $z$ fix such a leaf $x$ and send $z$ to a leaf $y\preceq\varphi(x)$ of $T$. If two distinct minimal points $z=x^{2\vartheta}$ and $z'=x'^{2\vartheta}$ were sent to the same $y$, then $\psi(y)\preceq\psi\varphi(x)=z$ and $\psi(y)\preceq z'$, so $z$ and $z'$ would be comparable, which is impossible for distinct minimal points. The map is injective, which gives the bound.
\end{proof}

\subsection{The pruned geodesic}\label{ssec:factorproof}
Lemmas~\ref{lem:prunematrix} and~\ref{lem:pruneleaves} bound the length and the leaf counts of the pruned geodesic.

\begin{proof}[Proof of Theorem~\ref{thm:factortwo}]
Let $\delta=d_I(T,S)$; for $\delta=0$ there is nothing to prove. Let $\gamma:[0,\delta]\to\MT$ be a $d_I$-geodesic, which exists by Theorem~\ref{thm:capacity}, so $d_I(\gamma(t),\gamma(t'))=|t-t'|$. Put $\vartheta(t)=\min\{t,\delta-t\}$ and $P(t)=\Prn_{\vartheta(t)}(\gamma(t))$. For $t,t'\in[0,\delta]$, take a $|t-t'|$-interleaving $(\varphi,\psi)$ between $\gamma(t)$ and $\gamma(t')$, and the pairs $(u,\varphi(u))$ for the leaves $u$ of $\gamma(t)$ and $(\psi(v),v)$ for the leaves $v$ of $\gamma(t')$. Their cophenetic matrices $H,H'$ present $\gamma(t)$ and $\gamma(t')$ and satisfy $\|H-H'\|_\infty\le|t-t'|$ by Lemma~\ref{lem:paired}, and Lemmas~\ref{lem:prunematrix} and~\ref{lem:labelled} give
\[
 d_I(P(t),P(t'))\le|t-t'|+|\vartheta(t)-\vartheta(t')|\le2|t-t'|.
\]
So $P$ is continuous and its length is at most $2\delta$; moreover $P(0)=T$ and $P(\delta)=S$, because $\vartheta(0)=\vartheta(\delta)=0$ and $\Prn_0$ is the identity. For $t\le\delta/2$, $d_I(\gamma(t),T)=t=\vartheta(t)$, so Lemma~\ref{lem:pruneleaves} gives $\#\Lv(P(t))\le n$; for $t\ge\delta/2$ the same argument with $S$ gives $\#\Lv(P(t))\le m$. Hence $P$ lies in $\MT_{\max(n,m)}\subseteq\MT_k$ and $d_k\le2\delta$, while $d_k\ge d_I$ holds because length dominates distance. Its first half has at most $n$ leaves and its second half at most $m$. For $k\ge2$ the constant $2$ is optimal by the last assertion in the proof of Theorem~\ref{thm:capacity}: the pair $T_k,S_k$ has $d_k=2d_I$. A tree with one leaf is determined by its birth, $d_I$ between two such trees is the absolute difference of their birth heights, and linear interpolation of the birth is a path in $\MT_1$ of that length. On $\MT_k$ the identity is $2$-Lipschitz from $(\MT_k,d_I)$ to $(\MT_k,d_k)$ and $1$-Lipschitz in the other direction, so the two metrics induce the same topology; for $k\ge2$ the optimal bi-Lipschitz constant is $2$.
\end{proof}

\section{The conjectures of Beers and Grindstaff}\label{sec:conjectures}

Theorems~\ref{thm:capacity} and~\ref{thm:factortwo} are statements about interleaving length. The conjectures of~\cite{BG26} are phrased for both the interleaving and the bottleneck length, and one identity of lengths proved by Beers and Grindstaff transfers the results from one to the other.

\subsection{Transfer to bottleneck length}\label{ssec:transfer}
For a $d_I$-continuous path $\gamma$ in $\MT$, the bottleneck length $L_{d_B}(\gamma)$ of Section~\ref{ssec:problem} is its length measured with the pseudometric $(U,V)\mapsto d_B(\Bars(U),\Bars(V))$. Beers and Grindstaff proved~\cite[Corollary~22]{BG26} that
\begin{equation}\label{eq:BGlength}
 L_{d_B}(\gamma)=L_{d_I}(\gamma)\qquad\text{for every }d_I\text{-continuous path }\gamma\text{ in }\MT.
\end{equation}
Only this identity of lengths is used, not an identity of distances.

\begin{corollary}[Bottleneck length]\label{cor:bottleneck}
For $k\ge\max(n,m)$, the infimum of $L_{d_B}$ over $d_I$-continuous paths from $T$ to $S$ inside $\MT_k$ equals $d_k(T,S)$. The optimal paths of Theorem~\ref{thm:formula} and the geodesics of Theorem~\ref{thm:capacity} have bottleneck length $d_k(T,S)$ and $d_I(T,S)$, respectively.
\end{corollary}

\begin{proof}
By~\eqref{eq:BGlength} the two length functionals agree on every competitor, so their infima over the same class agree, and the optimal paths, which are $d_I$-continuous by Lemma~\ref{lem:maxpath}, have equal lengths in both senses.
\end{proof}

\subsection{Answer to the conjectures}\label{ssec:scope}
With the transfer in hand, the two conjectures follow from the capacity theorem and the factor-two theorem.

\begin{proof}[Proof of Corollary~\ref{cor:conj}]
(i) Theorem~\ref{thm:capacity} gives a $d_I$-geodesic from $T$ to $S$ inside $\MT_{n+m-1}$; its interleaving length is $d_I(T,S)$, and by Corollary~\ref{cor:bottleneck} its bottleneck length is the same. The capacity cannot be lowered: for $n,m\ge2$ the sharp family of Theorem~\ref{thm:capacity} has $d_{n+m-2}=2\delta>\delta=d_I$, so no path inside $\MT_{n+m-2}$ has length $d_I$, for either length by~\eqref{eq:BGlength}; if exactly one of $n,m$ equals $1$, one endpoint already has $n+m-1$ leaves; and for $n=m=1$ no path lies in $\MT_0=\emptyset$.

(ii) Given $k\ge2$ and $\delta>0$, the pair $T_k,S_k$ of Theorem~\ref{thm:capacity} lies in $\MT_k$, has $d_I(T_k,S_k)=\delta$, and has $d_k(T_k,S_k)=2\delta$ because $k\le2k-2$; by Corollary~\ref{cor:bottleneck} the infimum of the bottleneck lengths over the same competitors is also $2\delta$. Theorem~\ref{thm:factortwo} gives $d_k\le2d_I$ for all $T,S\in\MT_k$.
\end{proof}

Every finite merge tree has at least one leaf, so no empty tree occurs and $\MT_0=\emptyset$. The competitors are paths, that is, $d_I$-continuous; maps that are only continuous for the bottleneck pseudometric form a larger class, in which different trees with the same barcode are at distance zero, and that class is not used.

\section{Canonical combs}\label{sec:combs}

For the simplest hierarchical structure, every finite branch attached directly to the oldest one, the leaf-constrained distance has a closed expression in terms of partial matchings of bars. The closed expression also bounds the distance from below for arbitrary trees with the given barcodes.

\subsection{Combs and an isometric section of the barcode map}\label{ssec:comb}
Among all trees with prescribed barcodes, canonical combs are at the least interleaving distance allowed by bottleneck stability. Write a barcode as $D=\{[s_0,\infty)\}\sqcup\{[s_i,e_i):i\in[n-1]\}$ with $s_0\le s_i<e_i$, repeated bars being indexed separately, and let $\Comb(D)$ be its canonical comb (Section~\ref{ssec:main}). Its barcode is $D$: by the elder rule each branch dies at its attachment height, ties with the essential leaf being broken in its favour. Its cophenetic matrix, with the essential leaf indexed by $0$, has $M_{00}=s_0$, $M_{ii}=s_i$, $M_{0i}=e_i$ and $M_{ii'}=\max\{e_i,e_{i'}\}$ for distinct $i,i'\ge1$.

\begin{lemma}[Comb isometry]\label{lem:combiso}
For barcodes $D,D'$ as above, $d_I(\Comb(D),\Comb(D'))=d_B(D,D')$.
\end{lemma}

\begin{proof}
Theorem~\ref{thm:stability} gives the lower bound. For the converse, let $D'=\{[s'_0,\infty)\}\sqcup\{[s'_j,e'_j):j\in[m-1]\}$ and choose a matching of bottleneck cost $\varepsilon=d_B(D,D')$. Define $\sigma(0)=0$; for $i\ge1$ put $\sigma(i)=j$ if $i$ is matched to $j$ and $\sigma(i)=0$ otherwise. Define $\tau(0)=0$, put $\tau(j)=i$ for a matched target bar $j$, and $\tau(j)=0$ for an unmatched target bar. The inequalities of Lemma~\ref{lem:E} for the comb matrices $M,N$ follow from the matching bounds as follows.

For the forward diagonal inequalities, $N_{00}=s'_0\le s_0+\varepsilon=M_{00}+\varepsilon$; for a matched $i\ge1$, $N_{\sigma(i)\sigma(i)}=s'_{\sigma(i)}\le s_i+\varepsilon$, and for an unmatched $i$, $N_{\sigma(i)\sigma(i)}=s'_0\le s_0+\varepsilon\le s_i+\varepsilon$. For $i\ne i'$ both finite and matched, their target indices are different by injectivity of the matching, so
\[
 N_{\sigma(i)\sigma(i')}=\max\{e'_{\sigma(i)},e'_{\sigma(i')}\}
 \le \max\{e_i,e_{i'}\}+\varepsilon=M_{ii'}+\varepsilon.
\]
If $i$ is matched and $i'$ is finite and unmatched, $N_{\sigma(i)0}=e'_{\sigma(i)}\le e_i+\varepsilon\le M_{ii'}+\varepsilon$. If both finite bars are unmatched, the left side is $s'_0\le s_0+\varepsilon\le M_{ii'}+\varepsilon$. For $i\ge1$ and $i'=0$, a matched $i$ gives $N_{\sigma(i)0}=e'_{\sigma(i)}\le e_i+\varepsilon=M_{i0}+\varepsilon$; an unmatched $i$ gives $N_{00}=s'_0\le s_i+\varepsilon<e_i+\varepsilon=M_{i0}+\varepsilon$. Symmetry of the matrices covers the reversed ordered pairs. These cases exhaust all forward inequalities. Interchange $D,D'$ and $\sigma,\tau$ to obtain the reverse inequalities, using exactly the same endpoint bounds of the symmetric bottleneck cost.

For compositions, $\tau\sigma(i)=i$ if $i=0$ or $i$ is matched, giving composition difference zero. If $i\ge1$ is unmatched then $\tau\sigma(i)=0$ and $M_{i0}-s_i=e_i-s_i\le2\varepsilon$. Similarly $\sigma\tau(j)=j$ if $j=0$ or $j$ is matched; otherwise $N_{j0}-s'_j=e'_j-s'_j\le2\varepsilon$. Thus $E(\sigma,\tau)\le\varepsilon$, so Lemma~\ref{lem:E} gives an $\varepsilon$-interleaving, proving equality.
\end{proof}

\subsection{Leaf-constrained distance between barcodes}\label{ssec:barcodecapacity}
Finite chains of partial matchings follow individual bars and control their number along barcode paths. For a nonnegative integer $K$, let $\mathcal B_K$ be the set of barcodes with one essential bar $[s_0,\infty)$, at most $K$ finite bars $[s,e)$ with $s<e$, and essential birth at most every finite birth, with the bottleneck distance. For $D,D'\in\mathcal B_K$, let $\widehat d_{B,K}(D,D')$ be the infimum of $d_B$-lengths of $d_B$-continuous paths from $D$ to $D'$ in $\mathcal B_K$. The bottleneck distance is a metric on $\mathcal B_K$. If $d_B(D,D')=0$, a matching of cost zero pairs every finite bar of $D$ with a finite bar of $D'$ with the same endpoints, leaves no finite bar unmatched, since finite bars have positive length, and the essential births coincide; hence $D=D'$. Symmetry follows by inverting a partial matching. For the triangle inequality, compose a matching of cost $\varepsilon_1$ from $D_1$ to $D_2$ and one of cost $\varepsilon_2$ from $D_2$ to $D_3$. A composed pair has endpoint displacement at most $\varepsilon_1+\varepsilon_2$. A finite bar of $D_1$ that is not matched in the first matching has half-length at most $\varepsilon_1$. A bar matched in the first but whose image is deleted in the second has half-length at most $\varepsilon_1+\varepsilon_2$, because the half-length changes by at most $\varepsilon_1$ across the first matching. The symmetric argument treats unmatched bars of $D_3$. Essential births differ by at most $\varepsilon_1+\varepsilon_2$ by the real triangle inequality. Thus the composed partial matching has cost at most $\varepsilon_1+\varepsilon_2$. Taking the minimum costs proves the triangle inequality. For $D$ as above and $D'=\{[s'_0,\infty)\}\sqcup\{[s'_j,e'_j):j\in[m-1]\}$, partial matchings $\mu$, their costs $c_\mu$ and the half-lengths $\pi_1\ge\dots\ge\pi_{n-1-|\mu|}$ and $\pi'_1\ge\dots\ge\pi'_{m-1-|\mu|}$ of the unmatched bars are as in Section~\ref{ssec:main}, and
\begin{equation}\label{eq:Theta}
 \Theta_K(\mu)=\max\Bigl\{c_\mu,\ \pi_1,\ \pi'_1,\ \max_{\substack{i+j=K-|\mu|+1\\ 1\le i\le n-1-|\mu|,\ 1\le j\le m-1-|\mu|}}(\pi_i+\pi'_j)\Bigr\}.
\end{equation}

\begin{lemma}[Simultaneous deletion and creation]\label{lem:count}
Let $K'=K-|\mu|$ with $K\ge\max(n-1,m-1)$, and $L\ge\max\{\pi_1,\pi'_1\}$. Then $\#\{i:\pi_i>t\}+\#\{j:\pi'_j>L-t\}\le K'$ for all $t\in[0,L]$ if and only if $L\ge\pi_i+\pi'_j$ whenever $i+j=K'+1$, where all indices in the counts and inequalities refer to actual unmatched bars: $1\le i\le n-1-|\mu|$ and $1\le j\le m-1-|\mu|$.
\end{lemma}

\begin{proof}
If $L<\pi_i+\pi'_j$ with $i+j=K'+1$, choose $t$ in the open interval $(L-\pi'_j,\pi_i)$; it is nonempty and contained in $[0,L]$ because $\pi_i,\pi'_j\le L$. At this time at least $i$ bars of $D$ and $j$ bars of $D'$ are counted. Conversely, if the count at $t$ is $\rho_1+\rho_2>K'$, both summands are positive, since each is at most $K'$ by the hypothesis on $K$. Take $i=\min\{\rho_1,K'\}$ and $j=K'+1-i$; then $1\le j\le\rho_2$, $\pi_i>t$ and $\pi'_j>L-t$, so $\pi_i+\pi'_j>L$.
\end{proof}

\begin{proposition}[Barcode capacity formula]\label{thm:barcodecap}
For $K\ge\max(n-1,m-1)$, $\widehat d_{B,K}(D,D')=\min_\mu\Theta_K(\mu)$, and the minimum is attained by an explicit piecewise linear path.
\end{proposition}

\begin{proof}
\emph{Upper bound.} Fix $\mu$ and $L=\Theta_K(\mu)$; if $L=0$, all bars are matched to identical bars and the constant path works. Otherwise define, for $0\le t\le L$, a barcode $\Pi(t)$ as follows. The essential birth moves linearly from $s_0$ to $s'_0$, and each matched pair has both endpoints moving linearly from $(s_i,e_i)$ to $(s'_j,e'_j)$; since $c_\mu\le L$, all these endpoints move with speed at most $1$. An unmatched bar $[s,e)$ of $D$ with half-length $\pi$ is replaced by $[s+t,e-t)$ for $t<\pi$ and omitted afterwards; an unmatched bar $[s',e')$ of $D'$ with half-length $\pi'$ is omitted for $t\le L-\pi'$ and equals $[s'+L-t,e'-L+t)$ afterwards. The essential birth is $s_0(t)=(1-t/L)s_0+(t/L)s'_0$, and it stays at most every finite birth. For a matched pair $(i,j)$ the birth is $s_{ij}(t)=(1-t/L)s_i+(t/L)s'_j$, and $s_{ij}(t)-s_0(t)=(1-t/L)(s_i-s_0)+(t/L)(s'_j-s'_0)\ge0$. For an unmatched bar of $D$ born at $s$, $s_0(t)-s_0=(t/L)(s'_0-s_0)\le t$ because $|s'_0-s_0|\le c_\mu\le L$, so $s_0(t)\le s_0+t\le s+t$. For an unmatched bar of $D'$ born at $s'$, $s_0(t)-s'_0=(1-t/L)(s_0-s'_0)\le L-t$, so $s_0(t)\le s'_0+L-t\le s'+L-t$. Matched bars keep positive length, which is an affine interpolation of two positive lengths, and the other bars are present only while their length is positive. Hence $\Pi(t)\in\mathcal B_K$ as soon as the count is right: the number of finite bars at time $t$ is $|\mu|+\#\{i:\pi_i>t\}+\#\{j:\pi'_j>L-t\}\le K$ by Lemma~\ref{lem:count}. For $t<t'$ match every bar present at both times to itself; endpoints move by at most $t'-t$; a bar that disappears between $t$ and $t'$ has half-length at most $t'-t$ at time $t$, and a bar created in between has half-length at most $t'-t$ at time $t'$. Hence $d_B(\Pi(t),\Pi(t'))\le t'-t$ and the path has length at most $L$. It joins $D$ to $D'$: at $t=0$ every unmatched bar of $D$ is present with its original endpoints and no unmatched bar of $D'$ is present, because $\pi'_1\le L$, and symmetrically at $t=L$.

\emph{Lower bound.} Let $\Gamma$ be a $d_B$-continuous path in $\mathcal B_K$ from $D$ to $D'$ of finite length $L>0$ (the case $L=0$ is trivial), parametrized as in Step~0 of the proof of Proposition~\ref{thm:normal}, with $d_B$ in place of $d_I$, so that it is $1$-Lipschitz on $[0,L]$. For $p\ge1$ let $\eta=L/p$ and for every $0\le\nu<p$ choose an optimal matching between the finite bars of $\Gamma(\nu\eta)$ and $\Gamma((\nu+1)\eta)$, of cost at most $\eta$. Distinguish all bar occurrences, even when endpoints coincide. The essential births at adjacent times also differ by at most $\eta$ by the same bottleneck bound. The chosen matchings form a layered graph in which every vertex has at most one predecessor and one successor; it is a disjoint union of chains. A chain is \emph{present} at the layers of its vertices. The chains joining a bar of $D$ (layer $0$) to a bar of $D'$ (layer $p$) define a partial matching $\mu_p$ of the finite bars of $D$ and $D'$, and, there being finitely many partial matchings, one $\mu$ occurs for infinitely many $p$; fix these $p$. A bar of $D$ or of $D'$ is called unmatched if it is not matched by $\mu$. (a) Along a chain joining the two endpoint barcodes, the birth displacement is at most the sum of $p$ successive birth displacements, each at most $\eta$, and similarly for the death displacement. The essential birth displacement has the same bound by the triangle inequality along the grid. Thus every term defining $c_\mu$ is at most $p\eta=L$. (b) The chain of an unmatched bar of $D$ of half-length $\pi$ does not reach layer $p$; it ends at some layer $\nu_0<p$, where its last bar is left unmatched by the chosen matching between the layers $\nu_0$ and $\nu_0+1$, so the half-length of that bar is at most $\eta$; since half-lengths change by at most $\eta$ per step, $\pi\le(\nu_0+1)\eta\le L$, and the chain is present at every layer $\nu$ with $\nu\eta<\pi$, because otherwise $\pi\le\nu\eta$. The same holds backwards for unmatched bars of $D'$. (c) Chains are disjoint, and a chain starting at an unmatched bar of $D$ cannot coincide with one ending at an unmatched bar of $D'$, because then the two bars would be matched by $\mu$. Hence at layer $\nu$,
\[
 |\mu|+\#\{i:\pi_i>\nu\eta\}+\#\{j:\pi'_j>L-\nu\eta\}\le K.
\]
If $L<\pi_i+\pi'_j$ for some $i+j=K-|\mu|+1$, the interval $(L-\pi'_j,\pi_i)$ contains a grid time $\nu\eta$ for large $p$ in the subsequence, where at least $K+1$ bars would be present, contradicting the definition of $\mathcal B_K$. Therefore every cross sum in $\Theta_K$ is at most $L$. Together with (a) and (b), $\Theta_K(\mu)\le L$. Since there are finitely many partial matchings, the smallest $\Theta_K$ is achieved. The upper construction for such a matching has length at most this smallest value, and the lower bound for every competitor implies its length is exactly that value.
\end{proof}

\subsection{Combs and arbitrary trees}\label{ssec:combtrees}
Lifting barcode paths by $\Comb$ and projecting tree paths by $\Bars$ transfers Proposition~\ref{thm:barcodecap} to merge trees.

\begin{proof}[Proof of Theorem~\ref{thm:combs}]
\emph{Lower bound for arbitrary trees.} Let $T,S$ have $\Bars(T)=D$ and $\Bars(S)=D'$ and let $k\ge\max(n,m)$. A path in $\MT_k$ is mapped by $\Bars$ to a $d_B$-continuous path in $\mathcal B_{k-1}$, because a tree with at most $k$ leaves has at most $k-1$ finite bars and its essential birth is its lowest birth; by Theorem~\ref{thm:stability} the image has no greater length. Since $k-1\ge\max(n-1,m-1)$, Proposition~\ref{thm:barcodecap} gives $d_k(T,S)\ge\widehat d_{B,k-1}(D,D')=\min_\mu\Theta_{k-1}(\mu)$.

\emph{Combs.} For $\Comb(D)$ and $\Comb(D')$ take the optimal barcode path $\Pi$ of Proposition~\ref{thm:barcodecap} with $K=k-1$. The path $t\mapsto\Comb(\Pi(t))$ consists of canonical combs with at most $k$ leaves, and it is $1$-Lipschitz for $d_I$ by Lemma~\ref{lem:combiso}, because $\Pi$ is $1$-Lipschitz for $d_B$. Hence $d_k(\Comb(D),\Comb(D'))\le\min_\mu\Theta_{k-1}(\mu)$, and the lower bound gives equality.

\emph{Two leaves.} Let $T,S$ have two leaves, with barcodes $\{[s_0,\infty),[s_1,e_1)\}$ and $\{[s'_0,\infty),[s'_1,e'_1)\}$. Every tree with two leaves is a canonical comb, because its single finite branch is attached to the oldest one. Put $\pi=(e_1-s_1)/2$, $\pi'=(e'_1-s'_1)/2$, $c_0=|s_0-s'_0|$ and $c=\max\{c_0,|s_1-s'_1|,|e_1-e'_1|\}$. The full matching has $\Theta_K=c$ for every $K$. The empty matching has $\Theta_1=\max\{c_0,\pi,\pi',\pi+\pi'\}=\max\{c_0,\pi+\pi'\}$, the only pair of indices with $i+j=2$ being $(1,1)$, and $\Theta_K=\max\{c_0,\pi,\pi'\}$ for $K\ge2$, since no pair of existing indices has $i+j=K+1\ge3$. With $K=k-1$ this gives
\begin{equation}\label{eq:twoleaf}
\begin{aligned}
 d_2(T,S)&=\min\bigl\{c,\ \max\{c_0,\pi+\pi'\}\bigr\},\\
 d_k(T,S)&=d_I(T,S)=\min\bigl\{c,\ \max\{c_0,\pi,\pi'\}\bigr\}\qquad(k\ge3),
\end{aligned}
\end{equation}
where $d_k=d_I$ for $k\ge3=n+m-1$ is Theorem~\ref{thm:capacity}.
\end{proof}

\begin{example}[Unequal persistences]\label{ex:unequal}
When the finite bars of $D$ are far from those of $D'$, every nonempty matching has a large cost $c_\mu$ and~\eqref{eq:Theta} depends only on the sorted half-lengths. Take the essential bar $[0,\infty)$ in both barcodes, finite bars $[10,20),[30,38),[50,52)$ in $D$ and $[100,110),[130,136),[150,154)$ in $D'$, with half-lengths $(5,4,1)$ and $(5,3,2)$. Every nonempty matching costs at least $50$, and the empty matching gives $d_4=7$, $d_5=6$ and $d_6=d_7=5=d_I$ for the two combs: six leaves already suffice for a geodesic, although Theorem~\ref{thm:capacity} only guarantees seven.
\end{example}

\section{Nested fibres under a leaf bound}\label{sec:nested}

When two trees share a barcode, the barcode lower bound of Theorem~\ref{thm:combs} vanishes, and the cost of a leaf constraint comes entirely from the hierarchy. For nested barcodes that cost is computed exactly at every capacity.

\subsection{Nested fibres}\label{ssec:nestedfibres}
Fix the nested barcode $D$ of Theorem~\ref{thm:nested}, with $r\ge2$ finite bars. A tree $U\in\cF(D)$ has $r+1$ leaves $u_0,\dots,u_r$, labelled $0,\dots,r$ by their births $s_0<\dots<s_r$, and $M_U(i,j)=h(\LCA(u_i,u_j))$ denotes its cophenetic matrix in these labels. Its finite deaths $e_1>\dots>e_r$ are distinct. By the elder-rule characterization in Section~\ref{ssec:barcodes}, a merger creates one fewer finite deaths than its number of downward components. Hence distinctness forces every branch point to have exactly two downward branches and also prevents two different branch points at the same height. Every finite death is a branch height and vice versa, so the branch heights of $U$ are exactly $e_1,\dots,e_r$; the off-diagonal cophenetic entries are therefore deaths. By the elder rule, the death of the leaf $u_j$, $j\ge1$, is the height at which it first meets an older leaf:
\begin{equation}\label{eq:elderdeath}
 e_j=\min_{i<j}M_U(j,i).
\end{equation}
Two trees of $\cF(D)$ are isomorphic if and only if their cophenetic matrices indexed by these labels coincide.

\begin{lemma}[Barcodes along paths of constant leaf count]\label{lem:constantcount}
Let $\gamma:[0,L]\to\MT$ be a path such that every $\gamma(t)$ has exactly $r+1\ge3$ leaves. The shortest finite bar length $\ell_{\min}(t)$ of $\Bars(\gamma(t))$ is continuous and positive, hence bounded below by some $\ell_0>0$. Let $e_{(1)}(t)\le\cdots\le e_{(r)}(t)$ be the list of all finite deaths of $\Bars(\gamma(t))$, sorted with multiplicity, and $G(t)=\min_{1\le i<r}\bigl(e_{(i+1)}(t)-e_{(i)}(t)\bigr)$; equal deaths are kept, so $G(t)=0$ exactly when two deaths coincide. Then $G$ satisfies $|G(t)-G(t')|\le2L_{d_I}(\gamma|_{[t,t']})$ for $0\le t\le t'\le L$.
\end{lemma}

\begin{proof}
Fix $t\in[0,L]$; the shortest finite bar length $\ell_{\min}(t)$ is positive because finite bars have positive length. Continuity gives, for every $t'$ in a sufficiently small relative neighbourhood of $t$, $d_I(\gamma(t),\gamma(t'))<\ell_{\min}(t)/2$. By Theorem~\ref{thm:stability} and finiteness of the matching set, a bottleneck matching exists with cost at most this distance. None of the $r$ finite bars at $t$ can be deleted, since deletion costs at least $\ell_{\min}(t)/2$. There are exactly $r$ finite bars at $t'$ as well; therefore the matching is a bijection of finite bars. Each pair of corresponding lengths differs by at most $2d_I(\gamma(t),\gamma(t'))$. Taking minima proves
\[
 |\ell_{\min}(t)-\ell_{\min}(t')|\le 2d_I(\gamma(t),\gamma(t'))
\]
for such $t'$. This proves continuity at every $t$. Since $[0,L]$ is compact and $\ell_{\min}$ is continuous and everywhere strictly positive, $\ell_0=\min_{t\in[0,L]}\ell_{\min}(t)>0$.

For a matching of two finite death lists with all paired entries within $\varepsilon$, their sorted lists also differ in sup norm by at most $\varepsilon$. Indeed, at least $i$ entries of the first list are at most its $i$-th smallest value; their matched entries are all at most that value plus $\varepsilon$, so the $i$-th smallest entry of the second list is at most the first plus $\varepsilon$. Exchange the lists for the opposite inequality. Thus sorted consecutive gaps move by at most $2\varepsilon$, and their minimum $G$ also moves by at most $2\varepsilon$.

For arbitrary $t<t'$ choose a sufficiently fine partition $t=t_0<t_1<\cdots<t_p=t'$ that makes each successive interleaving distance strictly smaller than $\ell_0/2$; this is possible by uniform continuity of $\gamma$ on $[t,t']$. At each step the bottleneck matching of cost at most $\varepsilon_i=d_I(\gamma(t_{i-1}),\gamma(t_i))$ is a bijection of the finite bars, as in the first part of the proof, so it matches the two death lists with paired entries within $\varepsilon_i$, and $|G(t_{i-1})-G(t_i)|\le2\varepsilon_i$. The triangle inequality for real numbers and the definition of path length give
\[
 |G(t)-G(t')|\le 2\sum_{i=1}^p d_I(\gamma(t_{i-1}),\gamma(t_i))
 \le 2L_{d_I}(\gamma|_{[t,t']}).
\]
The assertion also follows when the length is infinite (and the local bound already shows that $G$ is continuous). At $t=t'$ both sides are zero.
\end{proof}

\subsection{\texorpdfstring{The lower bound with $r+1$ leaves}{The lower bound with r+1 leaves}}\label{ssec:nestedlower}
The proof distinguishes whether a competing path loses a leaf, makes two deaths collide, or neither.

\begin{proposition}[Lower bound]\label{prop:nestedlower}
If $T,S\in\cF(D)$ are distinct, then $d_{r+1}(T,S)\ge\min\{\Delta_s,\Delta_e,\ell_*\}$ and $d_I(T,S)\ge\min\{\Delta_s,\Delta_e,\ell_*/2\}$.
\end{proposition}

\begin{proof}
Suppose a rectifiable competitor in $\MT_{r+1}$ has length $L<\min\{\Delta_s,\Delta_e,\ell_*\}$. Parametrize it by arc length as in Step~0 of Proposition~\ref{thm:normal}, obtaining a $1$-Lipschitz path $\gamma:[0,L]\to\MT_{r+1}$ with the same image. As $T$ and $S$ are distinct, $L\ge d_I(T,S)>0$ by Corollary~\ref{cor:metric}. The following three cases exhaust all possibilities.

\emph{Case 1: some $\gamma(t_*)$ has at most $r$ leaves.} Its barcode has at most $r-1$ finite bars, so every matching with $D$ leaves a finite bar of $D$ unmatched; all finite bars of $D$ have length at least $\ell_*$, because $e_i-s_i\ge e_r-s_r$ for every $i$. By Theorem~\ref{thm:stability} and the Lipschitz bound, $t_*\ge d_I(T,\gamma(t_*))\ge\ell_*/2$ and $L-t_*\ge d_I(\gamma(t_*),S)\ge\ell_*/2$, so $L\ge\ell_*$, contrary to the choice of $L$.

\emph{Case 2: every $\gamma(t)$ has $r+1$ leaves and $G(t_*)=0$ for some $t_*$.} The endpoints have $G(0)=G(L)=\Delta_e$, and the subarcs of $\gamma$ on $[0,t_*]$ and on $[t_*,L]$ have lengths at most $t_*$ and $L-t_*$. So Lemma~\ref{lem:constantcount} gives $\Delta_e\le2t_*$ and $\Delta_e\le2(L-t_*)$, hence $L\ge\Delta_e$, contrary to the choice of $L$.

\emph{Case 3: every $\gamma(t)$ has $r+1$ leaves and $G>0$ on $[0,L]$.} By Lemma~\ref{lem:constantcount} and compactness there are $\ell_0,G_0>0$ bounding the shortest finite bar and the death gaps from below. Choose $\zeta>0$ with $L+\zeta<\Delta_s$ and an integer $p$ with $\varepsilon=(L+\zeta)/p<\frac12\min\{\ell_0,G_0\}$. For $t_\nu=\nu L/p$ the trees $\gamma(t_\nu),\gamma(t_{\nu+1})$ are at distance less than $\varepsilon$, so they admit an $\varepsilon$-interleaving, and Lemma~\ref{lem:longpendant} gives a leaf bijection $\chi_\nu$ with births and cophenetic entries moving by at most $\varepsilon$. In each of the two consecutive trees the distinct off-diagonal values are deaths separated by at least $G_0>2\varepsilon$, by the elder-rule merger argument of Section~\ref{ssec:nestedfibres}, which applies to every tree with distinct deaths. To verify preservation of their weak order, consider two off-diagonal entries $c_1,c_2$ of the first tree and their corresponding entries $c'_1,c'_2$ in the second. If $c_2>c_1$, then $c'_2-c'_1\ge c_2-c_1-2\varepsilon\ge G_0-2\varepsilon>0$. If $c_2=c_1$, then $|c'_2-c'_1|\le2\varepsilon<G_0$; since distinct deaths are at least $G_0$ apart, this forces $c'_2=c'_1$. The case $c_2<c_1$ is the first case with the entries exchanged. Every off-diagonal entry in the second tree has a corresponding one in the first because $\chi_\nu$ is a bijection. Hence $\chi_\nu$ preserves the full weak order and induces an order-preserving bijection of the distinct death values, mapping the death of each rank to the death of the same rank. The composite $\chi=\chi_{p-1}\circ\dots\circ\chi_0$ from the leaves of $T$ to the leaves of $S$ therefore preserves the rank pattern of off-diagonal entries; since $T$ and $S$ both have the off-diagonal values $\{e_1,\dots,e_r\}$, $M_S(\chi(i),\chi(i'))=M_T(i,i')$ for $i\ne i'$. The births move by at most $p\varepsilon=L+\zeta<\Delta_s$, so $\chi$ fixes the labels $0,\dots,r-2$, which are separated from all other births by at least $\Delta_s$, and either fixes or exchanges $u=r-1$ and $v=r$. If $\chi$ is the identity, $M_T=M_S$ and $T\cong S$. If $\chi$ exchanges $u,v$, apply~\eqref{eq:elderdeath} in $S$: for the leaf $u$, $e_{r-1}=\min_{i<u}M_S(u,i)=\min_{i<u}M_T(v,i)$; for the leaf $v$, $e_r=\min\{M_S(v,u),\min_{i<u}M_S(v,i)\}=\min\{M_T(u,v),e_{r-1}\}$, because $\min_{i<u}M_S(v,i)=\min_{i<u}M_T(u,i)=e_{r-1}$ by~\eqref{eq:elderdeath} in $T$. Since $e_r<e_{r-1}$, $M_T(u,v)=e_r$. For $i<u$ the ultrametric inequality gives $M_T(v,i)\le\max\{e_r,M_T(u,i)\}=M_T(u,i)$ and $M_T(u,i)\le\max\{e_r,M_T(v,i)\}=M_T(v,i)$, because both are at least $e_{r-1}>e_r$. Hence the exchange of $u$ and $v$ preserves all off-diagonal entries of $M_T$, and $M_S=M_T$. In both cases $T\cong S$, a contradiction.

For the bound on $d_I$, suppose $d_I(T,S)<\min\{\Delta_s,\Delta_e,\ell_*/2\}$ and take an interleaving of that parameter $\varepsilon$. All finite bars have length at least $\ell_*>2\varepsilon$, so Lemma~\ref{lem:longpendant} gives a bijection $\chi$; both endpoint matrices have their off-diagonal entries in the same set $\{e_1,\dots,e_r\}$, whose distinct values are separated by at least $\Delta_e>\varepsilon$. Corresponding entries differ by at most $\varepsilon$, so they must be equal. Thus off-diagonal entries are preserved exactly, and the same endpoint argument from Case~3 applies directly: all labels $0,\dots,r-2$ are fixed since births move by less than $\Delta_s$; if the last two labels are exchanged, equation~\eqref{eq:elderdeath} forces their mutual meeting height to equal $e_r$ and their entries against every older label to coincide. Thus the exchange leaves the cophenetic entries unchanged and $T\cong S$.
\end{proof}

\subsection{Upper bounds}\label{ssec:nestedupper}
The lower bounds are attained by explicit paths; two of them follow from a general observation about bijective leaf maps. Let $W_0$ be the caterpillar obtained by starting with an upward ray from height $s_0$, the ray of the leaf $0$, and, successively for $i=1,\dots,r$, attaching the upward ray of the leaf born at $s_i$ to the ray of leaf $i-1$ at height $e_i$. This is possible because $s_{i-1}<s_i<e_i$ and, for $i\ge2$, $e_i<e_{i-1}$, so the attachment lies below the previous attachment. The elder rule gives $\Bars(W_0)=D$. Its matrix satisfies $M_{W_0}(i,i)=s_i$ and $M_{W_0}(i,i')=e_{\min\{i,i'\}+1}$ for $i\ne i'$, since for $i<i'$ the younger ray first joins the ray of $i$ at $e_{i+1}$.

\begin{lemma}[Bijective max paths]\label{lem:bijective}
If $T,S$ have $n$ leaves and $\sigma$ is a bijection with $E(\sigma,\sigma^{-1})\le L$, then $d_n(T,S)\le L$.
\end{lemma}

\begin{proof}
Take $\tau=\sigma^{-1}$. The $n$ mutual pairs $(i,\overline{\sigma(i)})$ are pairwise disjoint, so Lemma~\ref{lem:mutual} bounds the number of leaves of the max path of $(\sigma,\sigma^{-1},L)$ by $2n-n=n$ at every time, and Lemma~\ref{lem:maxpath} shows that it is a path from $T$ to $S$ of length at most $L$.
\end{proof}

\begin{proposition}[Upper bound]\label{prop:nestedupper}
There are pairs of distinct trees in $\cF(D)$ at $d_{r+1}$-distance at most $\Delta_s$, at most $\Delta_e$ and at most $\ell_*$, and a pair of distinct trees at $d_{r+2}$-distance at most $\ell_*/2$.
\end{proposition}

\begin{proof}
\emph{Birth gaps.} Fix $0\le i\le r-2$. Distinguish the positions of the leaves in $W_0$ from their birth labels. Construct $W'$ by exchanging the births at positions $i,i+1$, with all off-diagonal entries unchanged in position labels. This matrix still satisfies~\eqref{eq:coph}: every birth remains below $e_r$, and the off-diagonal inequalities are unaffected. At every height $e_j$ the merger in the caterpillar is between position $j-1$ and the cluster of positions $j,\dots,r$. For $j>i+1$, the oldest surviving position of the latter cluster is $j$, so birth $s_j$ dies at $e_j$. At $e_{i+1}$ the oldest positions on the two sides have births $s_{i+1}$ and $s_i$, so $s_{i+1}$ dies there and $s_i$ survives. At $e_i$ if $i\ge1$, birth $s_i$ dies to birth $s_{i-1}$; if $i=0$ it is essential. All mergers at larger heights $e_j$ for $j<i$ are unchanged. Thus the barcode of $W'$ is $D$. In birth labels, the meeting height of $i$ with $i+2$ changes from $e_{i+1}$ in $W_0$ to $e_{i+2}$ in $W'$, so the trees are distinct. In position labels the two matrices differ only in their two exchanged diagonal entries. The identity on positions and its inverse have zero composition cost and directional cost $s_{i+1}-s_i$ in~\eqref{eq:E}; Lemma~\ref{lem:bijective} gives $d_{r+1}(W_0,W')\le s_{i+1}-s_i$.

\emph{Death gaps.} Fix $1\le i\le r-1$. Construct $W''$ by attaching the subtree on positions $i+1,\dots,r$ to leaf $i-1$ at $e_{i+1}$, while leaf $i$ attaches to leaf $i-1$ at $e_i$. The subtrees below and above these two mergers are unchanged. At height $e_{i+1}$ the elder leaf of the subtree is $i+1$ and dies to $i-1$; at height $e_i$, leaf $i$ dies to the elder representative $i-1$. All other mergers keep their original elder deaths. Hence $W''\in\cF(D)$. The entry between $i$ and $i+1$ changes from $e_{i+1}$ to $e_i$, so the two trees are distinct. For $i'>i$, the pair $(i,i')$ changes from $e_{i+1}$ to $e_i$, and $(i-1,i')$ changes from $e_i$ to $e_{i+1}$. For any other pair the least common ancestor height is unchanged: pairs within the moved subtree are unchanged, and pairs meeting an earlier leaf $j<i-1$ still join at $e_{j+1}$; the pair $(i-1,i)$ remains at $e_i$. Diagonal heights are unchanged. Therefore the sup-norm difference of the matrices is $e_i-e_{i+1}$. For the identity bijection the composition terms vanish and the directional terms give this same cost. Lemma~\ref{lem:bijective} gives $d_{r+1}(W_0,W'')\le e_i-e_{i+1}$.

\emph{Youngest bar.} Let $W'''$ agree with $W_0$ except that the leaf $r$ joins the leaf $0$ at $e_r$. Its youngest bar still dies at $e_r$, and the other elder-rule intervals are unchanged, so $W'''\in\cF(D)$. The trees are distinct because $M_{W_0}(0,r)=e_1$ whereas $M_{W'''}(0,r)=e_r<e_1$. Present $W_0$ by its matrix on the labels $0,\dots,r$ and, for $0\le t\le\ell_*/2$, replace the row and column of the label $r$ by the comb-like row of a branch $[s_r+t,e_r-t)$ attached to the leaf $r-1$: diagonal $s_r+t$, entry $e_r-t$ against $r-1$, and the entry of $r-1$ against every other label. These matrices are cophenetic: they are the cophenetic matrices of the leaves $0,\dots,r-1$ of $W_0$ together with the lowest point of a branch attached to the ray of $r-1$ at height $e_r-t$, which is possible because $s_{r-1}<s_r<(s_r+e_r)/2\le e_r-t\le e_r<e_{r-1}$. At $t=\ell_*/2$ the label $r$ is an interior point of the branch of $r-1$, the presented tree has $r$ leaves, and all entries moved at speed at most $1$. Deleting the leaf born at $s_r$ from either endpoint leaves the same tree on labels $0,\ldots,r-1$. At $t=\ell_*/2$ the extra label lies at height $(s_r+e_r)/2$ on its chosen attachment ray; its position does not change this underlying unlabelled tree. Running the same construction backwards, with the branch attached to the ray of the leaf $0$ in place of that of $r-1$, which is possible because $s_0<e_r-t$, ends at $W'''$. The two halves therefore have the same middle tree and concatenate continuously. Lemma~\ref{lem:labelled} gives a path of length at most $\ell_*$ with at most $r+1$ leaves.

\emph{Youngest bar with a spare leaf.} Use $r+2$ labels: $0,\dots,r-1$ as in $W_0$, a label $r$ for a branch $[s_r+t,e_r-t)$ attached to $r-1$, and a label $r'$ for a branch $[s_r+\ell_*/2-t,\ e_r-\ell_*/2+t)$ attached to $0$, for $0\le t\le\ell_*/2$. The entry between $r$ and $r'$ is $M_{W_0}(0,r-1)=e_{1}$, independent of $t$, and every other cross entry is constant except the entry to its own attachment ray, which moves at speed $1$; each diagonal also moves at speed $1$. These statements follow because the moving attachment heights stay below $e_{r-1}$, and all other merger heights in the retained caterpillar are at least $e_{r-1}$. All displayed branches have nonnegative length and zero-length ones are represented by interior labels on their attachment rays. At $t=0$ the label $r'$ is an interior point and the presented tree is $W_0$; at $t=\ell_*/2$ the label $r$ is interior and the tree is $W'''$. The matrices are therefore $1$-Lipschitz in the entrywise sup norm, so Lemma~\ref{lem:labelled} gives a path of length at most $\ell_*/2$ with at most $r+2$ leaves.
\end{proof}

\begin{proof}[Proof of Theorem~\ref{thm:nested}]
Propositions~\ref{prop:nestedlower} and~\ref{prop:nestedupper} give $\sep_{r+1}(D)=\min\{\Delta_s,\Delta_e,\ell_*\}$. For $k\ge r+2$, $\sep_k(D)\ge\min_{T\ne S}d_I(T,S)\ge\min\{\Delta_s,\Delta_e,\ell_*/2\}$ by Proposition~\ref{prop:nestedlower}, and the birth-gap, death-gap and spare-leaf paths of Proposition~\ref{prop:nestedupper} attain this value with at most $r+2\le k$ leaves.
\end{proof}

\begin{example}[A hierarchical cost invisible to barcodes]\label{ex:nested3}
For $r=2$ the fibre has two trees, $T$ (the youngest leaf joins the essential leaf) and $S$ (it joins the leaf born at $s_1$), and Theorem~\ref{thm:nested} gives $d_3(T,S)=\min\{s_1-s_0,e_1-e_2,e_2-s_2\}$ and $d_k(T,S)=d_I(T,S)=\min\{s_1-s_0,e_1-e_2,(e_2-s_2)/2\}$ for $k\ge4$. For $D=\{[0,\infty),[1000,3000),[2000,2020)\}$ this is $d_I=10$, $d_3=20$, $d_4=10$. The barcode lower bound of Theorem~\ref{thm:combs} is $0$ here, since the endpoint barcodes coincide; the positive cost comes from changing which branch hosts the youngest bar.
\end{example}

\section{An explicit example with unrelated barcodes}\label{sec:example}

The formula of Theorem~\ref{thm:formula} can be evaluated by hand on a pair with different barcodes whose second tree is not a canonical comb. Theorem~\ref{thm:combs} supplies a barcode lower bound for this pair; the exact intrinsic distances follow from Theorem~\ref{thm:formula}. The incomparability witnesses are those of Table~\ref{tab:witness}.

\begin{proposition}[A strict three-leaf gap]\label{prop:example}
For
\[
 M=\begin{pmatrix}4&24&24\\24&-4&16\\24&16&8\end{pmatrix},\qquad N=\begin{pmatrix}-5&20&20\\20&2&11\\20&11&-1\end{pmatrix},
\]
the trees $T=\cT(M)$ and $S=\cT(N)$ satisfy $d_3(T,S)=17/2$ and $d_k(T,S)=d_I(T,S)=5$ for $k\ge4$.
\end{proposition}

\begin{proof}
In $T$ the lowest leaf is $2$; leaves $3$ and $1$ attach to its ray at heights $16$ and $24$, respectively, so $T$ is a comb. In $S$ the two younger leaves $2,3$ merge at $11$ before meeting the oldest leaf $1$ at $20$, so $S$ is not a comb. The leaf heights are $a=(4,-4,8)$ and $b=(-5,2,-1)$.

\emph{Reduction of the maps.} Suppose $E(\sigma,\tau)<17/2$. The reverse directional term with $j=j'=1$ is $a_{\tau(1)}-b_1=a_{\tau(1)}+5$, so $\tau(1)=2$. The composition term at the target leaf $1$ is $\frac12(N_{1,\sigma(2)}+5)$, so $\sigma(2)=1$. The composition term at the source leaf $1$ is $\frac12(M_{1,\tau\sigma(1)}-4)$, so $\tau\sigma(1)=1$; hence $\sigma(1)\in\{2,3\}$ and at least one of $\tau(2),\tau(3)$ equals $1$. If the other did not, the reverse directional term with $j=2$ and $j'=3$ would be $24-11=13$. Hence $\tau=(2,1,1)$, $\sigma(2)=1$, $\sigma(1)\in\{2,3\}$ and $\sigma(3)\in\{1,2,3\}$, which leaves six pairs.

\emph{Lower bound for $d_3$.} For each of these six pairs take $Q=\{2,3,\bar2,\bar3\}$ and, for the pairs $\{2,3\},\{2,\bar2\},\{2,\bar3\},\{3,\bar2\},\{3,\bar3\},\{\bar2,\bar3\}$, the witnesses $M,N,N,M,M,N$. Table~\ref{tab:witness} gives the triples $(\alpha,\beta,\kappa)$
\[
 (4,\infty,\infty),\ (\infty,9,24),\ (\infty,\tfrac{21}2,24),\ (8,\infty,22),\ (8,\infty,25),\ (\infty,\tfrac92,\infty),
\]
which do not depend on $\sigma(1)$ and $\sigma(3)$; hence $\alpha(Q,w)=4$, $\beta(Q,w)=9/2$, $\kappa(Q,w)=22$ and $\lambda(Q,w)=\min\{22,4+9/2\}=17/2$. Every other pair has $E\ge17/2$, so $\Lambda_3\ge17/2$ for all pairs and $d_3\ge17/2$ by Theorem~\ref{thm:formula}.

\emph{Lower bound for $d_I$.} A pair with $E<5$ would belong to the six-element family, but $\tau(3)=1$ makes the reverse directional term with $j=j'=3$ equal to $a_1-b_3=4-(-1)=5$.

\emph{Upper bound for $d_3$.} Take $\sigma=\tau=(2,1,1)$ and $L=17/2$. In the order forward directional, reverse directional, source composition and target composition, the four maxima in~\eqref{eq:E} are $-1,5,4,6$, respectively. Thus $E=6\le L$. With labels ordered $1,2,3,\bar1,\bar2,\bar3$, multiplication by $2$ gives integer entries. The matrices defining the max path are half of the displayed matrices:
{\renewcommand{\arraystretch}{1.22}
\[
2A=\begin{pmatrix}
8&48&48&48&21&15\\
48&-8&32&7&48&48\\
48&32&16&32&48&48\\
48&7&32&7&48&48\\
21&48&48&48&21&21\\
15&48&48&48&21&15
\end{pmatrix},\qquad
2B=\begin{pmatrix}
25&40&40&40&25&25\\
40&9&33&9&40&40\\
40&33&33&33&40&40\\
40&9&33&-10&40&40\\
25&40&40&40&4&22\\
25&40&40&40&22&-2
\end{pmatrix}.
\]}
The knots~\eqref{eq:knots}, obtained by taking the distinct values of $(A_{uv}-B_{uv}+L)/2$, are $0,\frac74,\frac{13}4,\frac{15}4,4,\frac{25}4,\frac{17}2$. Table~\ref{tab:k3} gives a sample time $t$ for every knot and every open interval between consecutive knots: the knot itself or the interval midpoint. The column $R$ gives the claimed leaf representatives. A certificate $u\to v$ in the fourth column means that $C_{uv}(t)=C_{uu}(t)$ and $C_{vv}(t)\le C_{uu}(t)$; in other words, the point of label $u$ is above, or coincides with, the point of label $v$. The final column gives the exact positive separation margin
\[
 g_R(t)=\min_{\{u,v\}\in\binom R2}\bigl(C_{uv}(t)-\max\{C_{uu}(t),C_{vv}(t)\}\bigr).
\]
Each label outside $R$ has a certificate with $v\in R$; together with $g_R(t)>0$ this proves that $R$ consists of one representative of each leaf. Indeed, any antichain has at most $|R|$ points because two points above the same representative are comparable, and $R$ itself is an antichain. The entries in the table follow by substituting $t$ into~\eqref{eq:maxpath} with the displayed matrices. For example, at $t=4$ the two representatives $\bar1,\bar3$ have heights $-1/2,7/2$ and meet at height $20$, giving margin $33/2$. Every other label lies above one of these two: $C_{1\bar3}=C_{11}=8$, $C_{2\bar1}=C_{22}=0$, $C_{3\bar1}=C_{33}=12$, and $C_{\bar2\bar3}=C_{\bar2\bar2}=13/2$. The other rows give the same inequalities with the indicated labels. Comparability and equality relations are constant on each open knot interval by Section~\ref{ssec:algo}, so the samples verify every time, including endpoints separately. The maximum number of leaves is three, so Lemma~\ref{lem:maxpath} gives $d_3(T,S)\le L=17/2$.

\begin{table}[htbp]
\centering
\caption{Exact certificates for the capacity-three upper path. The notation $u\to v$ and the margin $g_R$ are defined in the proof.}\label{tab:k3}
\small\renewcommand{\arraystretch}{1.45}\setlength{\tabcolsep}{4pt}
\begin{tabular}{ccccc}
\toprule
Time cell & Sample $t$ & $R$ & Dominance certificates & $g_R(t)$\\
\midrule
$0$ & $0$ & $1,2,3$ & $\bar{1}\to 2,\bar{2}\to 1,\bar{3}\to 1$ & $8$ \\
$(0,\tfrac{7}{4})$ & $\tfrac{7}{8}$ & $1,2,3$ & $\bar{1}\to 2,\bar{2}\to 1,\bar{3}\to 1$ & $\tfrac{25}{4}$ \\
$\tfrac{7}{4}$ & $\tfrac{7}{4}$ & $1,2,3$ & $\bar{1}\to 2,\bar{2}\to 1,\bar{3}\to 1$ & $\tfrac{9}{2}$ \\
$(\tfrac{7}{4},\tfrac{13}{4})$ & $\tfrac{5}{2}$ & $2,3,\bar{3}$ & $1\to \bar{3},\bar{1}\to 2,\bar{2}\to \bar{3}$ & $3$ \\
$\tfrac{13}{4}$ & $\tfrac{13}{4}$ & $2,3,\bar{3}$ & $1\to \bar{3},\bar{1}\to 2,\bar{2}\to \bar{3}$ & $\tfrac{3}{2}$ \\
$(\tfrac{13}{4},\tfrac{15}{4})$ & $\tfrac{7}{2}$ & $2,3,\bar{3}$ & $1\to \bar{3},\bar{1}\to 2,\bar{2}\to \bar{3}$ & $1$ \\
$\tfrac{15}{4}$ & $\tfrac{15}{4}$ & $2,3,\bar{3}$ & $1\to \bar{3},\bar{1}\to 2,\bar{2}\to \bar{3}$ & $\tfrac{1}{2}$ \\
$(\tfrac{15}{4},4)$ & $\tfrac{31}{8}$ & $3,\bar{1},\bar{3}$ & $1\to \bar{3},2\to \bar{1},\bar{2}\to \bar{3}$ & $\tfrac{1}{4}$ \\
$4$ & $4$ & $\bar{1},\bar{3}$ & $1\to \bar{3},2\to \bar{1},3\to \bar{1},\bar{2}\to \bar{3}$ & $\tfrac{33}{2}$ \\
$(4,\tfrac{25}{4})$ & $\tfrac{41}{8}$ & $\bar{1},\bar{2},\bar{3}$ & $1\to \bar{2},2\to \bar{1},3\to \bar{1}$ & $\tfrac{9}{4}$ \\
$\tfrac{25}{4}$ & $\tfrac{25}{4}$ & $\bar{1},\bar{2},\bar{3}$ & $1\to \bar{2},2\to \bar{1},3\to \bar{1}$ & $\tfrac{9}{2}$ \\
$(\tfrac{25}{4},\tfrac{17}{2})$ & $\tfrac{59}{8}$ & $\bar{1},\bar{2},\bar{3}$ & $1\to \bar{2},2\to \bar{1},3\to \bar{1}$ & $\tfrac{27}{4}$ \\
$\tfrac{17}{2}$ & $\tfrac{17}{2}$ & $\bar{1},\bar{2},\bar{3}$ & $1\to \bar{2},2\to \bar{1},3\to \bar{1}$ & $9$ \\
\bottomrule
\end{tabular}
\end{table}

\emph{Upper bound for $d_4$.} Take $\sigma=(3,1,1)$, $\tau=(2,1,1)$ and $L=5$. The same four maxima are $-1,5,4,9/2$, respectively, giving $E=5$. The knots are $0,\frac12,2,4,\frac92,5$, and
{\renewcommand{\arraystretch}{1.22}
\[
 A=\begin{pmatrix}4&24&24&24&7&4\\24&-4&16&0&24&24\\24&16&8&16&24&24\\24&0&16&0&24&24\\7&24&24&24&7&7\\4&24&24&24&7&4\end{pmatrix},\quad
 B=\begin{pmatrix}9&20&20&20&11&9\\20&1&13&1&20&20\\20&13&13&13&20&20\\20&1&13&-5&20&20\\11&20&20&20&2&11\\9&20&20&20&11&-1\end{pmatrix}.
\]}
Table~\ref{tab:k4} gives the corresponding exact certificates at every knot and one interior sample per open interval. The same antichain and domination argument shows that at most four leaves occur at every time. The resulting path has length at most $5$ by Lemma~\ref{lem:maxpath}; the previously established lower bound $d_I\ge5$ implies that its length is exactly $5=d_I$, so it proves the required upper bound for $d_4$. Since $d_I\le d_k\le d_4$ for $k\ge4$, equality holds for all such $k$.

\begin{table}[htbp]
\centering
\caption{Exact certificates for the capacity-four upper path, with the conventions of Table~\ref{tab:k3}.}\label{tab:k4}
\small\renewcommand{\arraystretch}{1.45}\setlength{\tabcolsep}{4pt}
\begin{tabular}{ccccc}
\toprule
Time cell & Sample $t$ & $R$ & Dominance certificates & $g_R(t)$\\
\midrule
$0$ & $0$ & $1,2,3$ & $\bar{1}\to 2,\bar{2}\to 1,\bar{3}\to 1$ & $8$ \\
$(0,\tfrac{1}{2})$ & $\tfrac{1}{4}$ & $2,3,\bar{3}$ & $1\to \bar{3},\bar{1}\to 2,\bar{2}\to \bar{3}$ & $\tfrac{15}{2}$ \\
$\tfrac{1}{2}$ & $\tfrac{1}{2}$ & $2,3,\bar{3}$ & $1\to \bar{3},\bar{1}\to 2,\bar{2}\to \bar{3}$ & $7$ \\
$(\tfrac{1}{2},2)$ & $\tfrac{5}{4}$ & $2,3,\bar{2},\bar{3}$ & $1\to \bar{3},\bar{1}\to 2$ & $\tfrac{3}{2}$ \\
$2$ & $2$ & $2,3,\bar{2},\bar{3}$ & $1\to \bar{3},\bar{1}\to 2$ & $3$ \\
$(2,4)$ & $3$ & $3,\bar{1},\bar{2},\bar{3}$ & $1\to \bar{3},2\to \bar{1}$ & $2$ \\
$4$ & $4$ & $\bar{1},\bar{2},\bar{3}$ & $1\to \bar{3},2\to \bar{1},3\to \bar{1}$ & $7$ \\
$(4,\tfrac{9}{2})$ & $\tfrac{17}{4}$ & $\bar{1},\bar{2},\bar{3}$ & $1\to \bar{3},2\to \bar{1},3\to \bar{1}$ & $\tfrac{15}{2}$ \\
$\tfrac{9}{2}$ & $\tfrac{9}{2}$ & $\bar{1},\bar{2},\bar{3}$ & $1\to \bar{3},2\to \bar{1},3\to \bar{1}$ & $8$ \\
$(\tfrac{9}{2},5)$ & $\tfrac{19}{4}$ & $\bar{1},\bar{2},\bar{3}$ & $1\to \bar{3},2\to \bar{1},3\to \bar{1}$ & $\tfrac{17}{2}$ \\
$5$ & $5$ & $\bar{1},\bar{2},\bar{3}$ & $1\to \bar{3},2\to \bar{1},3\to \bar{1}$ & $9$ \\
\bottomrule
\end{tabular}
\end{table}
\end{proof}

\section{Exact computational checks}\label{sec:verification}

The software and recorded outputs are available in the Zenodo archive~\cite{LeafZenodo}. The programs implement the finite formulas and reproduce the numerical examples, tables and Figure~\ref{fig:sharp}; the general results have mathematical proofs in Sections~\ref{sec:prelim}--\ref{sec:example}. The checks described below concern these finite instances and constructions. The certificate, barcode and pruning checks use exact rational arithmetic. A separate GPU check uses scaled integer arithmetic and compares its outputs with an independent rational calculation. File paths and commands are relative to the extracted archive; commands for scripts in \texttt{checks/} are run from that directory.

\subsection{Certificates for the explicit example}\label{ssec:certificates}
The example of Proposition~\ref{prop:example} comes with complete certificates covering all $3^3\cdot3^3=729$ pairs of maps at each capacity. A lower certificate for a pair is either an endpoint cost $E(\sigma,\tau)$ at least the claimed value or a set $Q$ with a witness for each of its pairs; an upper certificate lists the maps, the matrices $A,B$, all knots and the leaf counts. At capacity three, $723$ pairs are excluded by their endpoint cost and $6$ by a capacity witness; at capacity four all $729$ are excluded by their endpoint cost. The independent verifier {\urlstyle{tt}\path{code/independent_intrinsic_verify.py}}, which reconstructs the inequalities from~\eqref{eq:expanded} and counts leaves by a quotient filtration, replays both certificates and rejects five deliberately corrupted ones (a decreased value, a missing pair, a duplicated pair, an altered path matrix and an altered witness type). The sample times, all domination relations and the positive margins in Tables~\ref{tab:k3}--\ref{tab:k4} are additionally reproduced by {\urlstyle{tt}\path{code/check_example_tables.py}}, which evaluates the rational matrix entries and independently enumerates strict antichains at each sample. These calculations provide an additional arithmetic check of the explicit proof of Proposition~\ref{prop:example}.

\subsection{Independent checks on finite instances}\label{ssec:checks}
The finite search of Section~\ref{ssec:algo}, based on Theorem~\ref{thm:formula}, is implemented in the exact optimizer \texttt{code/intrinsic\_general\_exact.py}. A separate implementation in \texttt{checks/}, independent of the distributed certificate verifier, enumerates leaf maps and evaluates leaf counts at knots and midpoints. The command \texttt{python t3.py} in the \texttt{checks} directory reproduces $d_3=17/2$, $d_4=d_I=5$ for Proposition~\ref{prop:example} and $d_I=10$, $d_3=20$, $d_4=10$ for Example~\ref{ex:nested3}. The command \texttt{python t11.py} also reconstructs the paired matrices and leaf representatives of the example of Section~\ref{sec:example}.

\texttt{python t4.py 20261202 20} checks $49$ pairs of a comb instance and a capacity, comparing the intrinsic formula with the barcode formula, with no discrepancy; the same script checks the factor-two inequality on the retained instances. The count $49$ is a count of capacity evaluations, not a claim of $49$ distinct endpoint pairs. The command \texttt{python t5.py 20261202 10 0} checks ten nested three-bar fibres with no discrepancy.

{\urlstyle{tt}\path{code/check_elder_pruning.py}} generates $200$ finite trees with one to eight leaves using seed $20261202$; $126$ have repeated births and $136$ have repeated finite deaths. Using exact arithmetic and an event filtration independent of the optimizer, it verifies $2{,}220$ height-level bases over $\mathbb F_2$, $5{,}774$ structure-map identities for basis vectors, and $1{,}266$ pruning thresholds, including equality with half-lengths. The recorded runs report agreement in every case. The reproducibility package records the inputs, commands and exact outputs.

The optional GPU script {\urlstyle{tt}\path{code/check_gpu_integer.py}} evaluates the four maxima in~\eqref{eq:E} and their endpoint cost for all $729$ pairs of leaf maps in Proposition~\ref{prop:example}. Multiplication of costs by $2$ makes every value an integer for this input. Signed $64$-bit CUDA arithmetic on an NVIDIA GeForce RTX~3050 GPU reproduces all $2{,}916$ maxima and $729$ costs from an independent CPU calculation with rational arithmetic; the minimum cost is $d_I=5$. The script checks a conservative bound on intermediate values before GPU execution. Capacity thresholds and the certificate inequalities are verified separately by the exact CPU programs.

\section{Final comments}\label{sec:final}

The sharp universal capacity is $n+m-1$. At every capacity $k\ge2$, the optimal uniform distortion between $d_k$ and $d_I$ is two; at capacity one the distances coincide. The normal form of Proposition~\ref{thm:normal} reduces the exact value of $d_k$ to finitely many arithmetic thresholds.

The algorithm of Section~\ref{sec:algorithm} enumerates all pairs of leaf maps. More efficient methods under fixed leaf constraints remain to be developed. For sufficiently large $k$ the problem includes computation of $d_I$, so the approximation hardness discussed in Section~\ref{ssec:background} remains relevant. Anchoring removes one factor from the exact search for $d_I$ (Corollary~\ref{cor:anchored}); whether it also preserves smaller prescribed capacities remains open.

The closed expression for combs does not give $d_k$ for arbitrary trees with the same barcodes, as Example~\ref{ex:nested3} shows. A structural expression for $\sep_k(D)$ beyond nested barcodes is also open. Separation for other barcode classes and realization on a prescribed domain are treated in~\cite{PGPR-B,PGPR-C}.

\newpage
\section*{Code and data availability}
The source code and data needed to reproduce the computational results are included in the reproducibility archive identified by the Zenodo DOI \href{https://doi.org/10.5281/zenodo.24765447}{10.5281/zenodo.24765447}~\cite{LeafZenodo}. The accompanying reproducibility package contains the exact optimizer, the independent certificate verifier, the two complete certificates for Proposition~\ref{prop:example}, the exact arithmetic checks, an optional GPU verification script, recorded outputs and documented execution commands.

\end{document}